\documentclass[11pt,a4paper,english]{article}

\usepackage[margin=2.5cm]{geometry}
\usepackage{amsmath,amssymb,amsfonts,amsthm}
\usepackage{cite}
\usepackage{hyperref}
\usepackage{authblk}
\usepackage{mathtools}
\usepackage{tikz}
\usepackage{xifthen}
\usetikzlibrary{backgrounds}

\newcommand{\R}{\mathbb{R}}
\newcommand{\N}{\mathbb{N}}
\newcommand{\inner}[2]{\ifthenelse{\equal{#2}{}}{\left\langle\cdot,\cdot\right\rangle_{#1}}{\left\langle#2\right\rangle_{#1}}}
\newcommand{\norm}[2]{\ifthenelse{\equal{#2}{}}{\left\|\cdot\right\|_{#1}}{\left\|#2\right\|_{#1}}}
\newcommand{\fa}{\hbox{ for all }}
\newcommand{\calh}{\mathcal H}
\newcommand{\calv}{\mathcal V}
\newcommand{\calx}{\mathcal X}
\newcommand{\ns}{\calh_k(\calx)}
\newcommand{\sphere}{\mathbb S^{d-1}}
\DeclareMathOperator{\Sp}{span}
\DeclareMathOperator{\dist}{dist}
\DeclareMathOperator{\supp}{supp}
\DeclareMathOperator{\wce}{wce}
\DeclareMathOperator{\conv}{aco}
\DeclareMathOperator{\Lip}{Lip}
\DeclareMathOperator{\ba}{ba}

\newtheorem{theorem}{Theorem}
\newtheorem{proposition}[theorem]{Proposition}
\newtheorem{corollary}[theorem]{Corollary}
\newtheorem{lemma}[theorem]{Lemma}
 
\newtheorem{remark}[theorem]{Remark}
\newtheorem{assumption}[theorem]{Assumption}

\graphicspath{{./figures/}}

\title{Greedy kernel quadrature: entropy-based rates and optimal convergence of sequential Bayesian quadrature}
\author[1]{Toni Karvonen\thanks{toni.karvonen@lut.fi}}
\affil[1]{School of Engineering Sciences, LUT University (Lappeenranta, Finland)}
\author[2]{Gabriele Santin\thanks{gabriele.santin@unive.it}}
\affil[2]{Department of Environmental Sciences, Informatics and Statistics, Ca' Foscari University of Venice, Italy}
\date{\today}

\begin{document}
\maketitle
\begin{abstract}
Greedy algorithms select the nodes of kernel interpolation and kernel (Bayesian) quadrature adaptively, and their convergence is by now well understood in the 
uniform norm. 
For the error in the native space norm, which equals the worst-case error of the associated optimally weighted quadrature rule, only convergence without rate 
is known in general, and for target-adaptive selection rules only the rate $n^{-1/2}$ is known. 

In this paper we prove native space convergence rates for the entire scale of weak $\beta$-greedy algorithms, which includes the $P$-, $f$-, and $f/P$-greedy 
selections, the last of which coincides with sequential Bayesian quadrature.

The rates hold for kernel mean embeddings of finitely additive signed measures, a class that contains the targets of superconvergence for embedding 
into $L_q$, and they 
extend to real interpolation spaces. 
These error bounds are expressed in terms of the dyadic entropy numbers of the unit ball of the native space in the uniform norm or the absolute convex hull 
of kernel translates, two classical metric quantities
that can be estimated without regularity assumptions on the boundary of the domain, and apply to spheres, mixed-regularity Sobolev spaces, and to H\"older 
continuous kernels on metric spaces.

For Sobolev kernels of smoothness $\tau>d/2$ on domains in $\R^d$ and for doubling measures whose support satisfies an interior cone condition, we further show 
that every $\beta$-greedy rule with $\beta\geq 1$, 
including sequential Bayesian quadrature, attains the rate $n^{-\tau/d}$, which cannot be improved in general and is not affected by singularities 
of the density.
The $\mu$-average of the corresponding power function additionally decays at the rate $n^{-\tau/d+1/2}$.
\end{abstract}

% \tableofcontents

\section{Introduction}\label{sec:intro}

Kernel interpolation is a well established technique for the approximation of functions from scattered samples~\cite{Wendland2005}. 
For a function $f$ in the native space $\ns$ of a positive definite kernel $k$ on a set $\calx$, the interpolant $I_{X_n} f$ on a set of points 
$X_n\subset\calx$ is the $\ns$-orthogonal projection of $f$ onto the span of the kernel translates centered in $X_n$, and the quality of the approximation is 
thus entirely determined by the choice of $X_n$. 
Greedy algorithms address this choice by selecting the points incrementally, one at a time, according to a selection rule that may depend on the target 
function. 
Notable instances are the $P$-greedy, $f\cdot P$-greedy, $f$-greedy, and $f/P$-greedy selections~\cite{DeMarchi2005,SchWen2000,Dutta2021a,Mueller2009}, which 
are all 
members of the scale of $\beta$-greedy algorithms introduced in~\cite{Wenzel2022c}.

The convergence theory of these algorithms is by now rather complete if the error is measured in the uniform norm. Starting from the analysis of 
$P$-greedy~\cite{Santin2017x,Wenzel2021a}, convergence rates have been proven for the entire $\beta$-scale in~\cite{Wenzel2022c}, where it was shown in 
particular that adaptivity leads to a strictly faster convergence than any target-independent choice of the points, and they have been refined 
in~\cite{Santin2024a}, where the resulting rates are governed by the entropy numbers of the absolute convex hull of the kernel dictionary. These results build
on recent 
advances in the theory of general greedy algorithms in Hilbert spaces~\cite{Li2023}.

In this paper we consider instead the error measured in the norm of $\ns$. This is a stronger norm, and it is of independent interest because the native space 
error of interpolation is exactly the worst-case error of the weight-optimal quadrature rule. Namely, if $\lambda\in\ns'$ is a continuous linear functional on
$\ns$ with Riesz representer $v_\lambda$, then interpolating $v_\lambda$ on $X_n$ defines a quadrature rule with nodes $X_n$ whose worst-case error over the 
unit ball of $\ns$ is $\norm{\ns}{v_\lambda - I_{X_n} v_\lambda}$. Greedy interpolation of $v_\lambda$ is thus an adaptive kernel (or Bayesian) quadrature 
method, with points that are adapted to the functional~\cite{Schaback2014c,Santin2021,Karvonen2026c,Kanagawa2019b}.
In particular, $f/P$-greedy applied to $v_\lambda$ is sequential (conjugate) Bayesian quadrature~\cite{Huszar2012,Karvonen2026c}, since each 
step maximizes the one-step reduction of the worst-case error (Section~\ref{sec:quadrature}). The commonly used acquisition functions based on the posterior 
variance of the integral select the same point (see Section 5.2 in~\cite{Karvonen2026c}).

The analysis of this error differs significantly from the uniform case. 
On one hand,
convergence without rate is known under very mild assumptions: the work~\cite{Albrecht2024}
proves that $\|f-I_{X_n}f\|_{\ns}\to0$ for every $f\in\ns$ (even for generalized interpolation) and for all
$\beta\in[0,\infty]$, under a total boundedness condition. On the
other hand, no rate of convergence can hold for all functions in $\ns$, since the
native space norm of the interpolation error may decay arbitrarily slowly (Corollary 2.3 in~\cite{Karvonen2022}).

Rates can thus be expected only on proper subspaces, as is well known in the theory of 
superconvergence~\cite{Schaback1999a,Schaback2018a,Karvonen2026x,Wenzel2025b,Sloan2025}, where the error in $\ns$ is controlled for functions in the range 
$A^*(V')$ of the adjoint of a linear operator $A$ mapping $\ns$ into a Banach space $V$. 
The standard example is the embedding into $L_2(\calx)$, whose adjoint 
is the integral operator associated with the kernel.
The available results for greedy algorithms are far from the rates that are known for well distributed points. For target-adaptive selections, such as $f$- and 
$f/P$-greedy, the existing bounds~\cite{Wirtz2013,Santin2021,Schaback2014c} give a decay of order $n^{-1/2}$, independently of the smoothness of the kernel.
Results for target-independent points are much better, for example for Sobolev kernels of smoothness $\tau>d/2$ in $\R^d$ the uniform decay of the 
power function of $P$-greedy~\cite{Santin2017x,Wenzel2021a} combined with superconvergence~\cite{Karvonen2026x} give a worst-case quadrature error of order 
$n^{-\tau/d}$. 
Convergence rates for adaptive Bayesian quadrature were obtained in~\cite{Kanagawa2019} for different selection rules, with resulting rates that do 
not exceed those of target-independent points.

\subsection{Main contributions}\label{sec:contributions}
We prove convergence rates in the native space norm for the $\beta$-greedy algorithms, in their weak form, for all $\beta\in[0,\infty]$. 
The rates hold for targets in the class $\calv$ of kernel mean embeddings of bounded finitely additive signed measures on $\calx$ (Lemma~\ref{lemma:v}), which 
contains the kernel mean embeddings of all finite signed Borel measures when $k$ is continuous. For $v\in\calv$ we show in Theorem~\ref{th:convergence} 
that
\begin{equation*}
\norm{\ns}{v - I_{X_n} v}
\leq C \gamma^{-1} n^{-\frac{\min(1,\beta)}2}\big(n^{\frac12}\bar e_n\big)^{\frac1{\max(1,\beta)}} \norm{\calv}{v}, \;\; n\in\N,
\end{equation*}
where $\bar{e}_n$ is an upper bound on $e_n$, the $n$-th dyadic entropy number of either the unit ball of the native space in the uniform norm~\cite{Carl1981}, 
or of 
the absolute convex hull of the kernel dictionary (see Lemma~\ref{lemma:power_vs_entropy}).
Since $e_n\to0$ is equivalent to the total boundedness assumed in~\cite{Albrecht2024}, the
bound above can be read, for targets in $\calv$, as a quantitative version of their convergence result.
In particular, $f$-greedy ($\beta=1$) converges with the rate of $e_n$, 
$P$-greedy ($\beta=0$) with the rate of $n^{1/2}e_n$, and for $\beta>1$ the bound degrades towards the known $n^{-1/2}$.
By means of real 
interpolation these results extend to target functions in the real interpolation spaces $(\ns, \calv)_{\theta,\infty}$, $\theta\in(0,1)$ 
(see~\cite{Lunardi2018}), with a rate that scales continuously between no convergence, for $\theta\to 0$, and the rate above, for $\theta\to 1$ 
(Corollary~\ref{cor:theta}). We stress that this extension does not follow from a direct interpolation argument, since the points depend on the target function 
and thus the approximation operator is nonlinear.

These bounds have several consequences. 
For $f$-greedy and kernels whose native space is a
Sobolev space $W_2^\tau(\calx)$, $\calx\subset\R^d$, $\tau>d/2$, we obtain a
decay of order $n^{-\tau/d}$, which improves significantly on the known rate $n^{-1/2}$ for target-adaptive rules.
More generally, the error is controlled by a purely metric quantity, and we show that the entropy numbers of the absolute convex hull of the kernel dictionary, 
which 
appear 
in~\cite{Li2023,Santin2024a}, are equivalent, for regular sequences and up to constants, to the entropy numbers of the unit ball of $\ns$ in the 
uniform norm (Section~\ref{sec:entropy}). This is an extensively studied quantity in approximation and learning theory~\cite{Steinwart2008}, and sharp 
estimates are available well beyond the case of Sobolev kernels on Euclidean domains. Smoothness and dimension enter our bounds only through the decay of $\bar e_n$,
and in particular no regularity of the boundary is required. Since these entropy numbers are monotone with respect to the domain, it is sufficient to estimate 
them on any larger and more regular set, as done in~\cite{Wenzel2024a} for Kolmogorov widths.
Finally, our bounds hold for every $n\in\mathbb{N}$, differently from the uniform error bounds of~\cite{Wenzel2022c,Santin2024a}, which control only the 
minimal error over a block of consecutive iterations.
To illustrate the generality of the approach, we discuss several cases where the entropy numbers are known (Section~\ref{sec:notable}). In addition to Sobolev 
spaces on bounded domains in $\R^d$ and on spheres, we consider tensor product kernels whose native spaces are Sobolev spaces of mixed regularity, and H\"older 
continuous kernels on metric spaces, which also recovers recent rates for pivoted Cholesky decomposition~\cite{Jeong2025}.

Our second main result shows that the degradation of Theorem~\ref{th:convergence} for $\beta>1$ can be completely removed for Sobolev kernels. Namely, 
if $\ns$ is norm equivalent to $W_2^\tau(\calx)$ with $\tau>d/2$, and for kernel mean embeddings of positive measures $\mu$ that are doubling on a support satisfying a cone
condition, every weak $\beta$-greedy rule with $\beta\in[1,\infty]$ has worst-case quadrature error of order $n^{-\tau/d}$ (Theorem~\ref{th:sobolev_doubling}). 
This includes $f/P$-greedy, i.e., sequential Bayesian quadrature, and this rate cannot be improved in general.
To the best of our knowledge, these are the first rates faster than $n^{-1/2}$ for sequential Bayesian quadrature.
Moreover, the result is achieved by showing that a small native space error forces the power function to be small on average with respect to 
$\mu$ (Lemmas~\ref{lemma:lower_set} and~\ref{lemma:feedback}, and Proposition~\ref{prop:power_mu}).

We remark that the core of our convergence argument is due to~\cite{Li2023}, where entropy-based rates are proven for the orthogonal greedy algorithm and for 
target functions in the variation space of a general dictionary.
Our contribution is to show that this mechanism applies to the scale of $\beta$-greedy 
algorithms, to express the resulting rates in terms of the entropy numbers of the unit 
ball, and to improve the rates for $\beta>1$ in the Sobolev setting.
Moreover, we identify the class $\mathcal V$ as the natural target space, and we introduce a new
estimate showing that the regions where the power function is large have small $\mu$-measure, controlled by the native space norm of the residual.
\subsection{Organization of the paper}\label{sec:organization}

The paper is organized as follows. Section~\ref{sec:background} collects the required background on kernel interpolation, greedy algorithms in the 
$\beta$-scale, sequential kernel quadrature and kernel mean embeddings of finitely additive measures, and real interpolation. 
In Section~\ref{sec:entropy} we recall the notion of entropy numbers and relate the entropy of the absolute convex hull of the kernel dictionary to that of the 
unit 
ball of the native space in the uniform norm, and bound it for smoothly parametrized kernel dictionaries.
The convergence results are presented in Section~\ref{sec:convergence}. After some general statements,
Section~\ref{sec:conv_restricted} proves rates for kernel mean embeddings and related interpolation spaces, Section~\ref{sec:discussion} discusses their 
relation with earlier 
results on greedy quadrature and superconvergence, and Section~\ref{sec:notable} specializes the bounds to Sobolev kernels on Euclidean domains and on spheres, 
to H\"older continuous kernels on metric spaces, and to mixed-regularity Sobolev spaces. 
Section~\ref{sec:sobolev_special} improves these rates for Sobolev kernels 
and doubling measures for $\beta>1$, and in particular for sequential Bayesian quadrature. 
Section~\ref{sec:numerics} presents numerical experiments, and Section~\ref{sec:conclusions} presents some conclusions.
A few technical proofs are postponed to
Appendix~\ref{sec:proofs}.

\section{Kernels, greedy algorithms, quadrature, and real interpolation}\label{sec:background}
We start by collecting the background and notation that will be instrumental to our analysis.

\subsection{Kernel spaces and interpolation}
Given a metric space $\emptyset\neq\calx$, we consider a strictly positive definite kernel $k:\calx\times\calx\to\R$ with 
$\kappa_\calx\coloneqq \sup_{x\in\calx}\sqrt{k(x,x)}<\infty$, and denote by $\ns$ its native space, or Reproducing Kernel Hilbert Space, which embeds 
continuously into $\ell_\infty(\calx)$, the space of bounded 
functions on $\calx$, with embedding constant $\kappa_\calx$.

% We will need restrictions and extensions of this space: if $\emptyset \neq \calx'\subseteq\calx\subseteq\calx''$ and $k$ is well defined and strictly 
% positive definite on $\calx''$, then there is an extension operator $E_{\calx''}:\ns\to \calh_k(\calx'')$ such that for all $f\in\ns$ it holds 
% $f_{|\calx'}\in % \calh_k(\calx')$, $E_{\calx''}f\in \calh_k(\calx'')$, and
% % \begin{equation}\label{eq:extension_restriction}
% \norm{\calh_k(\calx')}{f_{|\calx'}}
% \leq\norm{\calh_k(\calx)}{f}
% =\norm{\calh_k(\calx'')}{E_{\calx''} f},
% \end{equation}
% see Theorem 10.46 and Theorem 10.47 in~\cite{Wendland2005}.\checkme{check continuity.}

Let $X_n\coloneqq\{x_1, \dots, x_n\}\subset\calx$, where here and throughout the paper we use the subscript to mean that the set contains $n\in\N$ 
pairwise distinct points.
We denote as $I_{X_n} f$ the unique kernel interpolant of $f\in\ns$ on $X_n$, which is the $\ns$-orthogonal projection of $f$ onto $V(X_n)\coloneqq 
\Sp\{k(\cdot, x_i):x_i\in X_n\}$.
The interpolant can be written in the basis of translates $\{k(\cdot, x_i)\}_{i=1}^n$ or in the cardinal basis $\{u_i\}_{i=1}^n$, $u_i(x_j)=\delta_{ij}$, i.e., 
\begin{equation}\label{eq:ker_interp}
I_{X_n} f
= \sum_{i=1}^n \inner{\ns}{f, u_i} k(\cdot, x_i)
= \sum_{i=1}^n \inner{\ns}{f, k(\cdot, x_i)} u_i
= \sum_{i=1}^n f(x_i) u_i.
\end{equation}
The resulting interpolation error can be controlled by the power function
\begin{equation}\label{eq:def_pf}
P_{X_n}(x)
\coloneqq\norm{\ns}{k(\cdot, x)-I_{X_n} k(\cdot, x)}
=\sup\limits_{f\in\ns, \norm{\ns}{f}=1}|f(x) - I_{X_n}f(x)|
,\;\; x\in\calx,
\end{equation}
which satisfies
\begin{equation}\label{eq:pf_zero}
P_{X_n}(x)=0\iff x\in X_n, \quad P_{X_{n+1}}(x)\leq P_{X_{n}}(x) \fa x\in\calx,
\end{equation}
and gives the worst-case error bound
\begin{equation}\label{eq:pf_bound}
|f(x) - I_{X_n}f(x)|\leq P_{X_n}(x)\norm{\ns}{f-I_{X_n}f}\leq P_{X_n}(x)\norm{\ns}{f}\;\;\fa f\in\ns,x\in\calx.
\end{equation}

\subsection{Greedy algorithms in the $\beta$-scale}\label{sec:intro_greedy}
The interest in this paper is on algorithms in the $\beta$-greedy scale for $\beta\in[0,\infty]$, see~\cite{Wenzel2022c}.

Given $f\in\ns$, they select a sequence of nested point sets $\emptyset\eqqcolon X_0\subset X_1\subset\dots\subset\calx$ with $X_{n}\coloneqq 
X_{n-1}\cup\{x_{n}\}$.
Specifically, letting $r_n\coloneqq f-I_{X_n}f$, for $\beta\in(0,\infty]$ define
\begin{equation}\label{eq:beta_greedy}
\eta_{n,\beta} (x)
\coloneqq  \frac{\left|r_{n-1}(x)\right|}{P_{X_{n-1}}(x)}\cdot P_{X_{n-1}}(x)^{\frac1{\beta}}, \;\;x\in \calx\setminus X_{n-1},
\end{equation}
and $\eta_{n,0}(x)\coloneqq P_{X_{n-1}}(x)$. 
Letting $\gamma\in(0,1]$ and defining 
\begin{equation}\label{eq:sup_rho_n}
\rho_{n,\beta}\coloneqq \sup\limits_{x\in\calx\setminus X_{n-1}} \eta_{n,\beta} (x),
\end{equation}
the weak $\beta$-greedy algorithm selects any point $x_{n}\in\calx\setminus X_{n-1}$ with
\begin{equation}\label{eq:weak_beta_greedy}
\eta_{n,\beta} (x_{n})\geq \gamma \cdot \rho_{n,\beta},
\end{equation}
where $\gamma =1$ is admissible whenever the supremum is attained, e.g., for $\calx$ compact and $k$ continuous if $\beta<\infty$. We remark in particular that 
$f/P$-greedy with $\gamma=1$ may be undefined on infinite $\calx$ (see~\cite[Theorem 1]{Wirtz2013} and~\cite[Example 6]{Wenzel2021a}).
For $\beta>0$, $\rho_{n,\beta}=0$ implies $f=I_{X_{n-1}}f$, while $\rho_{n,0}=0$ is 
possible only if $\calx$ is finite and $X_{n-1}=\calx$. In both cases the algorithm can stop.
The cases $\beta=0$, $\beta=1/2$, $\beta=1$ and 
$\beta=\infty$ are the $P$-, $f\cdot P$- (or power-scaled-residual), $f$-, and $f/P$-greedy algorithms~\cite{SchWen2000,Mueller2009,DeMarchi2005,Dutta2021a}.

Observe that the selection rule~\eqref{eq:beta_greedy} is not formulated as the one introduced in~\cite{Wenzel2022c}, but uses instead, for all $\beta>0$, the 
parametrization that~\cite{Wenzel2023Thesis} uses for $\beta\geq 1$. The two are different but equivalent, as motivated in Section 3.5.1 
in~\cite{Wenzel2023Thesis} and Remark 5 in~\cite{Wenzel2022c}.

The $f/P$-greedy selection is locally optimal in the $\ns$ norm (Lemma 4 in~\cite{Wirtz2013}). Indeed, for any set $X_{n-1}\subset\calx$ it is easy to see that
\begin{equation}\label{eq:norm_split}
\norm{\ns}{f-I_{X_{n-1}\cup\{x\}}f}^2
=\norm{\ns}{r_{n-1}}^2 - \frac{|r_{n-1}(x)|^2}{P_{X_{n-1}}^2(x)}\;\;\fa x\in\calx\setminus X_{n-1},
\end{equation}
and, if $x_{n}$ is selected by $f/P$-greedy with $\gamma=1$, then
\begin{equation}\label{eq:f_p_optimal}
\norm{\ns}{f-I_{X_{n-1}\cup \{x_n\}}f} \leq \norm{\ns}{f-I_{X_{n-1}\cup \{x\}}f} \;\;\fa x\in \calx\setminus X_{n-1}.
\end{equation}
The $\ell_\infty$ convergence of these algorithms has been analyzed in~\cite{Wenzel2022c}, following earlier partial results~\cite{Santin2017x,Wenzel2021a}. A 
slightly improved rate has been obtained in~\cite{Santin2024a}, which more importantly established a connection with certain entropy numbers, that we will 
recall in Section~\ref{sec:entropy}, and which will be the fundamental tool for our analysis.
Convergence in the $\ns$ norm has been addressed in~\cite{Wirtz2013,Santin2021,Albrecht2024}. 
We prove rates for the whole $\beta$-scale and target functions in a broad class, improving these results in some notable cases.

\subsection{Sequential kernel quadrature}\label{sec:quadrature}
When applied to Riesz representers of linear functionals, kernel interpolation produces weight-optimal quadrature, and is equivalent to Bayesian 
quadrature with a zero-mean Gaussian process prior with covariance $k$ and noise-free observations, i.e., conjugate Bayesian quadrature in~\cite{Karvonen2026c}.
Namely, the worst-case quadrature error for a linear and continuous functional $\lambda\in\ns'$  given pairwise distinct points $X_n\subset\calx$ is defined as
\begin{equation*}
\wce(\lambda, X_n)
\coloneqq \inf\limits_{w\in\R^n}\sup\limits_{\norm{\ns}{f}\leq 1}\left|\lambda(f) - \sum_{i=1}^n w_i f(x_i)\right|.
\end{equation*}
This infimum is actually a minimum, with unique optimal weights $w\in\R^n$ given by the coefficients of the kernel interpolant $I_{X_n}(v_\lambda)$ of the 
Riesz representer, which is $v_\lambda(x)\coloneqq\lambda(k(\cdot, x))$ (Theorem 16.7 in~\cite{Wendland2005}). 
The resulting quadrature formula is $Q_{X_n,\lambda}(f)\coloneqq  
\sum_{i=1}^n w_i f(x_i) = \lambda(I_{X_n}f)$, and the weights can equivalently be expressed as $w_i=\lambda(u_i)$, the functional applied to the cardinal 
basis in~\eqref{eq:ker_interp}.
Moreover, the worst case error coincides with the $\ns$-norm interpolation error of $v_\lambda$, i.e., 
\begin{equation}\label{eq:wce_vs_h_norm}
\wce(\lambda, X_n)
= \norm{\ns}{v_\lambda-I_{X_n}v_\lambda},
\end{equation}
showing that $\ns$-errors for interpolating $v_\lambda$ are exactly worst-case quadrature bounds.

Choosing the nodes $X_n$ is an optimization problem in its own right.
As jointly choosing $X_n$ is a nonconvex problem, and with~\eqref{eq:wce_vs_h_norm} in mind, greedy interpolation algorithms can be used to 
sequentially select these points and produce nested quadrature rules. 
In particular, $f/P$-greedy with $\gamma=1$ applied to $v_\lambda$  is commonly known in this setting as 
sequential conjugate Bayesian quadrature~\cite{Huszar2012} (see also Section 5.2 in~\cite{Karvonen2026c}, which also includes acquisition functions), and each 
step 
is locally optimal, i.e., it maximizes the one-step reduction of $\wce$ by~\eqref{eq:f_p_optimal} (see also~\cite{Schaback2014c}). 

Given the embedding $\iota:\ns\to \ell_\infty(\calx)$ we can in particular consider $\mu\in \ell_\infty'(\calx)=\ba(\calx)$, the space of bounded 
finitely additive signed measures on the power set $\mathcal P(\calx)$, with norm coinciding with the total variation norm, i.e., 
\begin{equation*}
\norm{TV}{\mu}= \sup_{f\in \ell_\infty(\calx), \norm{\ell_\infty(\calx)}{f}\leq 1}\left|\int_\calx f d\mu\right|.
\end{equation*}
The linear functional $\lambda_\mu\coloneqq \mu\circ \iota$ is bounded on $\ns$ since 
\begin{equation}\label{eq:lambda_mu}
|\lambda_\mu(f)| 
= |\mu(\iota(f))| 
\leq \norm{TV}{\mu}\norm{\ell_\infty(\calx)}{f}
\leq \kappa_\calx \norm{TV}{\mu}\norm{\ns}{f}\;\;\fa f\in\ns,
\end{equation}
and in this case the Riesz representer generalizes the kernel mean embedding of $\mu$~\cite{Smola2007}, i.e., 
\begin{equation}\label{eq:riesz_lambda_mu}
v_{\mu}(x)\coloneqq v_{\lambda_\mu}(x) = \lambda_\mu(k(\cdot, x)) = \int_\calx k(x, y) d\mu(y),
\quad
\int_\calx f d\mu = \inner{\ns}{v_\mu, f}\;\;\forall f\in\ns.
\end{equation}
Most commonly, one takes $\mu\in \mathcal M(\calx)$ to be a finite signed Borel measure. This setting is covered if $k$ is continuous, since in 
this case $\ns\hookrightarrow C_b(\calx)$, the space of bounded continuous functions, thus $\mu\in\ell_\infty'(\calx)$ and 
then~\eqref{eq:riesz_lambda_mu} is the usual kernel mean embedding. 
These embeddings, which are required to run the greedy algorithms, are available in closed form for many pairs of kernels and measures~\cite{Briol2025}.

\subsection{Real interpolation}\label{sec:real_int}
We will make use of some basic facts on real interpolation, for which we refer to Chapter 6 in~\cite{DeVore1993} or Chapter 1 in~\cite{Lunardi2018}.
Consider $\ns$ and a Banach space $\calv\hookrightarrow \ns$.
For $f\in \ns$ and $t>0$, the $K$-functional is
\begin{equation}\label{eq:K_funct}
K(t, f)\coloneqq \inf_{v\in \calv} \left(\norm{\ns}{f-v} + t \norm{\calv}{v}\right),
\end{equation}
and for $\theta \in (0,1)$ we define the norm
\begin{equation}\label{eq:interp_norm_inf}
\norm{\theta,\infty}{f} \coloneqq \sup_{t>0} t^{-\theta} K(t, f).
\end{equation}
The real, $\infty$-interpolation space between $\ns$ and $\calv$ is the space
\begin{equation*}
(\ns, \calv)_{\theta,\infty}\coloneqq \{f\in \ns: \norm{\theta,\infty}{f}<\infty\},
\end{equation*}
and it is a Banach space with norm $\norm{(\ns, \calv)_{\theta,\infty}}{}\coloneqq\norm{\theta,\infty}{}$.
Moreover, $\calv\hookrightarrow (\ns,\calv)_{\theta,\infty}\hookrightarrow \ns$, and the endpoint $\theta=0$ gives $\ns$ with the same norm, since 
$\norm{0,\infty}{f}=\norm{\ns}{f}$.

\section{Estimates on entropy numbers}\label{sec:entropy}
The convergence theory of greedy kernel interpolation builds in an essential way on the estimate of certain entropy numbers~\cite{Carl1981,Steinwart2008}.

For a Banach space $(V, \|\cdot\|_V)$\footnote{The notion can be equivalently formulated for $(V, \rho_V)$ a metric space. We will need this only in 
Corollary~\ref{cor:holder}.}, a bounded subset $M\subseteq V$, and $n\in\N$, the $n$-th metric entropy number of $M$ is
\begin{equation*}
\varepsilon_n(M, \|\cdot\|_V)
\coloneqq\inf\left\{\varepsilon > 0: \exists\ x_1, \dots, x_{n}\in V: M\subseteq \bigcup_{i=1}^n B_V(x_i, \varepsilon)\right\},
\end{equation*}
and the dyadic entropy number is
\begin{equation*}
e_n(M, \|\cdot\|_V)
\coloneqq \varepsilon_{2^{n-1}}(M, \|\cdot\|_V),
\end{equation*}
where $B_V(x_i, \varepsilon)\coloneqq \{v \in V: \norm{V}{v-x_i}\leq \varepsilon\}$ is a closed ball. 
We omit the subscript $V$ when $V=\R^d$.
These balls can equivalently be chosen to be open, and the points $x_1, \dots, x_n$ can be restricted to be in $M$, up to multiplying $e_n(M)$ by $2$ (equation 
A.36 in~\cite{Steinwart2008}). In particular, $M$ and its closure $\overline M$ have the same entropy numbers, and we need not to care whether $M$ is closed.
Moreover, $e_n(M)\leq e_n(N)$ if $M\subseteq N\subseteq V$ are both bounded, and $\lim_{n\to\infty} e_n(M)=0$ if and only if $M$ is
precompact in $V$ (equation (1.1.5) in~\cite{Carl1990}).
Entropy numbers can be defined for a linear and continuous operator $T:W\to V$ between Banach spaces $V, W$ by setting
\begin{equation}\label{eq:entropy_operator}
e_n(T)\coloneqq  e_n(T(B_W), \norm{V}{}),\;\;n\in\N,
\end{equation}
where $B_W\coloneqq B_W(0, 1)$, so that $T(B_W)$ is bounded in $V$, and $e_n(T)\to0$ if and only if $T$ is compact.
Furthermore, the absolutely convex hull of $M\subseteq V$ is the convex and centrally symmetric set
\begin{equation}\label{eq:aco}
\conv(M)
\coloneqq\left\{\sum_{i=1}^m c_i v_i: m\in\N, v_i\in M, c_i\in\R, \sum_{i}|c_i|\leq 1\right\},
\end{equation}
which is precompact if $M$ is precompact. We will consider the entropy numbers
\begin{equation*}
e_n\big(\conv(k(\calx)),\norm{\ns}{}\big),\;\;
e_n\big(B_{\ns},\norm{\ell_\infty(\calx)}{}\big),
\end{equation*}
corresponding to $V=\ns$, $M\coloneqq \conv(k(\calx))$, $k(\calx)\coloneqq \left\{k(\cdot, x): x\in\calx\right\}$, and to $V\coloneqq \ell_\infty(\calx)$, 
$M\coloneqq 
B_{\ns}$. Both sets $M$ are bounded in their $V$ since $\kappa_\calx<\infty$.
The first number appears naturally in the study of greedy algorithms~\cite{Li2023,Santin2024a}, while the second one is extensively studied in approximation 
and learning theory~\cite{Steinwart2008}, and it is the quantity for which most estimates are available.
We link these two numbers and relate them to kernel interpolation in the following lemma, which extends Lemma 2.1 and Theorem 3.4 in~\cite{Santin2024a}. Recall 
that a positive sequence $\{a_n\}_{n\in\N}$ is regular if there is $C>0$ such that $a_{n}\leq Ca_{2n}$. This includes for example algebraically decaying 
sequences.
\begin{lemma}\label{lemma:power_vs_entropy}
Let $\emptyset\neq \calx\subseteq \calx'$, $\calx'$ be a metric space, and let $k:\calx'\times\calx'\to\R$ be a strictly positive definite kernel with 
$\kappa_{\calx'}<\infty$.
Let $\bar e_n$ satisfy one of the following inequalities for each $n\in\N$:
\begin{itemize}
\item $e_n\big(\conv(k(\calx')),\norm{\calh_k(\calx')}{}\big)\leq \bar e_n$.
\item $e_n\big(B_{\calh_k(\calx')},\norm{\ell_\infty(\calx')}{}\big)\leq \bar e_n$, where $\lim_n\bar e_n\to0$ and $\{\bar e_n\}_n$ is regular.
\end{itemize}
Then there is $c_{e}\geq 1$ such that for all $n\in\N$, $\ell\in\N_0$, and arbitrary points $X_{n+\ell}\coloneqq \{x_1, \dots, x_{n+\ell}\}\subseteq\calx$ it 
holds
\begin{equation}\label{eq:power_prod_vs_entropy}
\left(\prod_{i=\ell+1}^{n+\ell} P_{X_{i-1}}^{2}(x_i)\right)^{1/n}
\leq c_{e}^2\cdot n \cdot \bar e_n^2.
\end{equation}
\end{lemma}
\begin{proof}
Since $X_{n+\ell}\subset\calx\subset\calx'$ and $k$ is well defined on $\calx'$, the values of the power function $P_{X_{i-1}}(x_i)$ coincide for 
$\ns$ and $\calh_k(\calx')$. We can thus apply Lemma 2.1 and Theorem~3.4 in~\cite{Santin2024a} in $\calh_k(\calx')$, obtaining
\begin{equation*}
\left(\prod_{i=\ell+1}^{\ell+n} P_{X_{i-1}}^{2}(x_i)\right)^{1/n}
% =\left(\left(\prod_{i=1}^n P_{X_{i-1}}(x_i)\right)^{\frac{1}{n}}\right)^{2}
\leq 5 n\cdot e_n^2(\conv(k(\calx'),\norm{\calh_k(\calx')}{})\;\;\fa n\in\N,
\end{equation*}
proving the result for the first case with $c_e=\sqrt{5}$.

For the second case we use a standard duality argument for convex hulls~\cite{Gao2004,Steinwart2000}. We let $T:\ell_1(\calx')\to \calh_k(\calx')$ with $T(c) 
\coloneqq \sum_{x\in\calx'} c_x k(\cdot, x)$, so that $\conv(k(\calx')) \subset T(B_{\ell_1(\calx')})$ by~\eqref{eq:aco}, and thus $e_n(\conv(k(\calx'))\leq 
e_n(T)$ by~\eqref{eq:entropy_operator} and by monotonicity.
We estimate $e_n(T)$ by duality.
The adjoint is $T':\calh_k(\calx')=\calh_k'(\calx')\to \ell_{\infty}(\calx')$, defined by
\begin{equation*}
T'(u)(c)=\inner{\calh_k(\calx')}{u, T(c)}=\sum_{x\in \calx'} c_x \inner{\ns}{u,k(\cdot, x)}=\sum_{x\in \calx'} c_x u(x),
\end{equation*}
i.e., $T'(u)=(u(x))_{x\in \calx}$, the embedding of $\calh_k(\calx')$ into $\ell_\infty(\calx')$, and
thus, again by~\eqref{eq:entropy_operator}, $e_n(T') = e_n(B_{\calh_k(\calx')}, \norm{\ell_\infty(\calx')}{})\leq \bar e_n$, and in particular $T'$ is compact 
since $\bar e_n\to0$.
Since $T'$ compact implies $T$ compact, and since $\bar e_n$ is regular, we can apply Proposition 2 in~\cite{Steinwart2000} and obtain that there is $C\geq1$ 
such 
that $e_n(T)\leq C\bar e_n$. Setting $c_e\coloneqq \sqrt{5}C$ concludes the second case.
\end{proof}

Observe that the lemma allows us to choose $\calx'$ as convenient, avoiding regularity assumptions on $\calx$, mimicking the idea used in~\cite{Wenzel2024a} for 
Kolmogorov $n$-widths.

\begin{remark}
The determinant of the kernel matrix $K_n\in\R^{n\times n}$, $(K_n)_{ij}\coloneqq k(x_i, x_j)$, can be written as 
$    \det K_n = \prod_{i=1}^{n-1} P_{X_{i-1}}(x_i)^2.
$
Therefore Lemma~\ref{lemma:power_vs_entropy} gives bounds on $\det K_n$ in terms of entropy numbers, see also Proposition 4.1 
in~\cite{Santin2024a}.
\end{remark}

The second option in Lemma~\ref{lemma:power_vs_entropy} allows us to rely on the vast literature on entropy numbers.
The first one instead does not require regularity assumptions on the sequence and can be estimated directly from the smoothness of the kernel, using the theory 
of 
smoothly parametrized dictionaries of~\cite{Siegel2022b}, which was applied to the kernel dictionary $k(\calx)$ in~\cite{Santin2024a,Haasdonk2026b}. To recall 
this construction, for an open set $\calx\subseteq\R^d$ and $s=m+\alpha$ with $m\in\N_0$, $\alpha\in(0,1]$, we use the Lipschitz seminorm
\begin{equation*}
\norm{\Lip(s,L_\infty(\calx))}{u}\coloneqq\max_{|\xi|=m}\sup_{\substack{y,z\in\calx\\ y\neq z}}
\frac{|D^\xi u(y)-D^\xi u(z)|}{\|y-z\|^\alpha},
\end{equation*}
which is defined whenever $u$ is sufficiently smooth. We have the following.
\begin{proposition}\label{prop:smooth_dictionary}
Let $\emptyset\neq\calx\subseteq\calx'\subset\R^d$, where $\calx'$ is an open and bounded ball, and let $k$ be strictly positive definite on $\calx'$ with 
$\kappa_{\calx'}<\infty$. Assume that there are $s>0$ and $c_s>0$ such that
\begin{equation}\label{eq:lip_embedding}
\norm{\Lip(s,L_\infty(\calx'))}{u}
\leq c_s\norm{\calh_k(\calx')}{u} \;\;\fa u\in\calh_k(\calx').
\end{equation}
Then there is $c>0$, independent of $n$, such that
\begin{equation*}
e_n\coloneqq e_n\big(\conv(k(\calx')),\norm{\calh_k(\calx')}{}\big)
\leq c n^{-\frac12-\frac sd},\;\; n\in\N.
\end{equation*}
\end{proposition}
\begin{proof}
The result is simply Proposition 3.5 in \cite{Santin2024a}, which uses the entropy bound of~\cite{Siegel2022b}. We formulate it here with the only 
difference that we are using an enclosing ball $\calx'$ to remove regularity assumptions on $\calx$, as done in Lemma~\ref{lemma:power_vs_entropy} (see also 
Remark 6 in \cite{Haasdonk2026b}).
\end{proof}
Condition \eqref{eq:lip_embedding} holds for example if $\calh_k(\calx')$ is continuously embedded into the H\"older space $C^{m,\alpha}(\overline{\calx'})$, 
and this happens e.g. for Sobolev kernels (see Section~\ref{sec:notable}), or if $k\in C^{2m,2\alpha}(\calx'\times\calx')$ with $\calx'\subset\R^d$ bounded 
(see Section 
3.4 in~\cite{Santin2024a}).

\begin{remark}\label{rem:manifold}
If $\mathcal{M}$ is a compact smooth $d$-dimensional manifold, possibly with boundary, and $\calx\subseteq \mathcal{M}$, then 
Proposition~\ref{prop:smooth_dictionary} holds with $\calx'$ replaced by $\mathcal{M}$, provided \eqref{eq:lip_embedding} holds for $u$ composed to each 
coordinate chart (see Theorem 5 and Lemma 8 in 
\cite{Haasdonk2026b}). This covers in particular the sphere $\calx=\sphere$, with $d-1$ in place of $d$.
\end{remark}

\section{Native space convergence of greedy algorithms}\label{sec:convergence}
We now show the $\ns$-convergence of the greedy algorithms of Section~\ref{sec:intro_greedy}. 
We first obtain Proposition~\ref{prop:lambda_convergence}, addressing the case of general target functions $v\in\ns$, for which we should expect 
arbitrarily slow convergence (Corollary 2.3 in~\cite{Karvonen2022}). 
This 
result will however be the key step to obtain full convergence for a suitable class of functions in Section~\ref{sec:conv_restricted} and for Sobolev 
spaces in Section~\ref{sec:sobolev_special}.

We need the following modification of Lemma 7 in~\cite{Wenzel2022c} and Lemma 3.1 in~\cite{Santin2024a}. The case $\beta=0$ is treated directly in the 
proof of Theorem~\ref{th:convergence}.
\begin{lemma}\label{lemma:weak_beta_greedy}
Let $\emptyset\neq \calx$ be a metric space and let $k:\calx\times\calx\to\R$ be a strictly positive definite kernel with $\kappa_\calx<\infty$.
Let $\beta\in(0,\infty]$, let $\gamma\in(0,1]$ be admissible and, for $v \in \ns$, let $X_n$ be selected by~\eqref{eq:weak_beta_greedy} for $n\in\N$. 
Letting $r_n\coloneqq v-I_{X_n}v$, we have
\begin{equation}\label{eq:lemma_rho_case}
\norm{\ns}{r_n}^2\le \norm{\ns}{r_{n-1}}^2-\frac{\gamma^2}{P_{X_{n-1}}(x_n)^{2/\beta}}\cdot \rho_{n,\beta}^2.
\end{equation}
Moreover,
\begin{equation}\label{eq:bound_ri_second}
\rho_{n,\beta}
\geq
\begin{cases}
c_\beta\norm{\ell_\infty(\calx)}{r_{n-1}}, &\beta\geq1\\
&\\
c_\beta\norm{\ell_\infty(\calx)}{r_{n-1}}^{\frac1\beta} \norm{\ns}{r_{n-1}}^{1-\frac1\beta},&\beta\in(0,1),
\end{cases}
\end{equation}
where $c_\beta\coloneqq 1$ if $\beta\in[0,1]$, while
$c_{\beta}\coloneqq
\kappa_\calx^{\frac{1}{\beta}-1}$ for $\beta> 1$.
% \begin{equation*}
% c_{\beta}\coloneqq
% \begin{cases}
% \left(\sup_{x\in\calx}\sqrt{k(x,x)}\right)^{\frac{1}{\beta}-1},&\beta> 1\\
% 1, &\beta\in[0,1].
% \end{cases}
% \end{equation*}
\end{lemma}
\begin{proof}
The proof follows by simple manipulations of the selection rule~\eqref{eq:beta_greedy} and the norm splitting~\eqref{eq:norm_split}. The full argument is in
Appendix~\ref{app:weak_beta_greedy}.
\end{proof}
We further make use of the following result from~\cite{Li2023}. 
% We give a full proof in Appendix~\ref{sec:proofs}.
\begin{lemma}[Lemma 4.2 in~\cite{Li2023}]\label{lemma:li_recurrence}
Let $\{a_n\}_{n\geq 0}$ and $\{b_n\}_{n\geq 1}$ be non-negative sequences with
\begin{equation}\label{eq:seq_one}
a_n\leq a_{n-1}(1-b_{n} a_{n-1}), \;\; n\geq 1.
\end{equation}
Then
\begin{equation*}
a_n \leq n^{-1} \left(\prod_{i=1}^n b_i^{-1}\right)^{1/n}\;\;\fa n\geq 1,
\end{equation*}
where the right-hand side equals $+\infty$ if some $b_i=0$.
\end{lemma}

We now present the first convergence result, which applies to any general target function $v\in\ns$ but is conditional on the existence of 
inequality~\eqref{eq:lambda_hyp}. Observe that this result does not 
cover $\beta=0$.
The proof follows that of Theorem 4.3 in~\cite{Li2023} (see also Theorem 5.1 in~\cite{Santin2021} and Theorem 3.7 in~\cite{DeVore1996}).
\begin{proposition}\label{prop:lambda_convergence}
Let $\emptyset\neq \calx\subseteq \calx'$, $\calx'$ be a metric space, and let $k:\calx'\times\calx'\to\R$ be a strictly positive definite kernel with 
$\kappa_{\calx'}<\infty$. Assume that $\bar e_n$ is one of the two cases of Lemma~\ref{lemma:power_vs_entropy}.
Let $\beta\in(0,\infty]$, $\gamma\in(0,1]$ be admissible, and, for $v\in \ns$ and $n\in\N$, let $X_n\subset\calx$ be selected by~\eqref{eq:weak_beta_greedy}.

If $\Lambda_i> 0$ is such that
\begin{equation}\label{eq:lambda_hyp}
\norm{\ns}{r_{i-1}}^2 \leq \rho_{i,\beta} \Lambda_i,\;\;i\in\N,
\end{equation}
then for every $n\in\N$, $j\in\{0, \dots, n-1\}$, and $m\coloneqq n-j$ we have
\begin{equation}\label{eq:conv_lambda}
\norm{\ns}{v-I_{X_n} v}
\leq
\gamma^{-1} c_e^{\frac1\beta} \left(\max\limits_{i=j+1,\dots, n}\Lambda_{i}\right) m^{\frac{1-\beta}{2\beta}} \bar e_m^{\frac{1}{\beta}}.
\end{equation}
\end{proposition}
\begin{proof}
We start from~\eqref{eq:lemma_rho_case} and insert~\eqref{eq:lambda_hyp} to obtain
\begin{align}\label{eq:tmp_bound_lambda}
\norm{\ns}{r_n}^2
&\leq \norm{\ns}{r_{n-1}}^2-\frac{\gamma^2}{\Lambda_n^2P_{X_{n-1}}(x_n)^{2/\beta}}\norm{\ns}{r_{n-1}}^4\nonumber\\
&= \norm{\ns}{r_{n-1}}^2\left(1-\frac{\gamma^2}{\Lambda_n^2P_{X_{n-1}}(x_n)^{2/\beta}}\norm{\ns}{r_{n-1}}^2\right).
\end{align}
We now set
\begin{align*}
a_n&\coloneqq \norm{\ns}{r_{n}}^2,\;\;n\geq 0,\\
b_n&\coloneqq \gamma^{2}/(\Lambda_n^2 P^{2/\beta}_{X_{n-1}}(x_n)),\;\;n\geq 1,
\end{align*}
so that $a_n, b_n$ are non-negative for all $n\in\N_0$, and we can rewrite~\eqref{eq:tmp_bound_lambda} as
\begin{equation}\label{eq:conv_recursion}
a_n\leq a_{n-1}(1 - b_n a_{n-1}).
\end{equation}
This holds for any $n\in\N$. 
Now fix a single $n\in\N$, pick $j\in\{0, \dots, n-1\}$, and let $a'_i\coloneqq a_{j+i}$ for $i\in\N_0$ and $b'_i\coloneqq b_{j+i}$ 
for $i\in\N$. These sequences are still non-negative and satisfy~\eqref{eq:conv_recursion}.
We can thus apply Lemma~\ref{lemma:li_recurrence} and set $m=n-j$ to get that
\begin{align}\label{eq:later_for_aposteriori}
\norm{\ns}{r_{n}}^2
&=\norm{\ns}{r_{j+m}}^2
= a'_m
\leq m^{-1} \left(\prod_{i=1}^m (b'_{i})^{-1}\right)^{1/m}
= m^{-1} \left(\prod_{i=1}^m b_{j+i}^{-1}\right)^{1/m}\\
&= m^{-1} \left(\prod_{i=j+1}^{j+m} b_{i}^{-1}\right)^{1/m}
%  = m^{-1} \gamma^{-2} \left(\prod_{i=j+1}^{j+m} \Lambda_i^2 P_{X_{i-1}}(x_i)^{2/\beta}\right)^{1/m}\\
% &
\leq m^{-1} \gamma^{-2} \left(\max_{i=j+1,\dots, n}\Lambda_{i}^2\right) \left(\prod_{i=j+1}^{j+m} P_{X_{i-1}}(x_i)^{2/\beta}\right)^{1/m}.\nonumber
\end{align}
Using the bound~\eqref{eq:power_prod_vs_entropy} with $\ell=j$ and taking a square root further gives
\begin{align*}
\norm{\ns}{r_{n}}
&\leq m^{-1/2} \gamma^{-1} \left(\max_{i=j+1,\dots, n}\Lambda_{i}\right) (c_e^2 m\cdot \bar e_m^2)^{1/(2\beta)}\\
&=  \gamma^{-1}c_e^{1/\beta} \left(\max_{i=j+1,\dots, n}\Lambda_{i}\right) m^{(1-\beta)/(2\beta)} \bar e_m^{1/\beta},
\end{align*}
which is~\eqref{eq:conv_lambda}.
\end{proof}
Observe that the proposition proves no convergence yet, since the term $\max_{i=j+1,\dots, n} \Lambda_i$ in~\eqref{eq:conv_lambda} may be arbitrarily 
growing. We will bound it for a class of functions in the next section.

\subsection{Rates for kernel mean embeddings}\label{sec:conv_restricted}

We now obtain full convergence restricting to a subset of the target functions $v\in\ns$. 
Namely, letting again $\iota:\ns\to\ell_\infty(\calx)$ be the embedding , we consider the image of its adjoint under the Riesz map, i.e.,  
\begin{align}\label{eq:class_v}
\calv
\coloneqq 
% \iota'(\ell_\infty'(\calx))
% &=
\{v_{\mu}:\mu\in\ell_\infty'(\calx)\},
\end{align}
i.e., the set of kernel mean embeddings of $\mu\in \ba(\calx)$ (Section~\ref{sec:quadrature}). 
We have the following simple characterization.
\begin{lemma}\label{lemma:v}
For $v\in\ns$ let 
\begin{equation*}
\norm{\calv}{v}\coloneqq\sup\limits_{f\in\ns\setminus\{0\} } \frac{|\inner{\ns}{v,f}|}{\norm{\ell_\infty(\calx)}{f}} = \min\{\norm{TV}{\mu}: v=v_\mu\}.
\end{equation*}
Then $(\calv, \norm{\calv}{})$ is a Banach space, $\calv\hookrightarrow\ns$ with $\norm{\ns}{v}\leq \kappa_\calx \norm{\calv}{v}$, and
\begin{equation*}
\calv = \{v\in \ns: \norm{\calv}{v} < +\infty\}.
\end{equation*}
\end{lemma}
\begin{proof}
If $v=v_{\mu}$ for $\mu\in \ba(\calx)$ then by definition $\inner{\ns}{v_{\mu}, f} = \mu(f)$ for $f\in\ns$, and~\eqref{eq:lambda_mu} gives 
thus $\norm{\calv}{v} \leq \norm{TV}{\mu}$. If instead $\norm{\calv}{v}=C<\infty$, then by the Hahn-Banach theorem the functional $\inner{\ns}{v, \cdot}$ 
extends from $(\ns, \norm{\ell_\infty(\calx)}{})$ to a functional $\mu\in\ell_\infty'(\calx)$, with $\norm{TV}{\mu}\leq C$ and $v=v_{\mu}$. 
Thus $(\calv, \norm{\calv}{})$ is isometrically isomorphic to the dual of $(\ns, \norm{\ell_\infty(\calx)}{})$, and in particular it is a Banach space.
\end{proof}
This choice of $\calv$ is very general and it covers quadrature of $\mu\in \ell_\infty'(\calx)$, and the whole function class considered 
in~\cite{Santin2021}, and it relates to the parametrization used in studying superconvergence. We will further discuss these relations in 
Section~\ref{sec:discussion}. Moreover, $k(\cdot, x)\in\calv$ for all $x\in\calx$, and thus $\calv$ is dense in $\ns$.

Specializing Proposition~\ref{prop:lambda_convergence} to $v\in\calv$ we obtain the following result, which covers also the case $\beta=0$.
\begin{theorem}\label{th:convergence}
Under the assumptions of Proposition~\ref{prop:lambda_convergence}, assume that $\beta\in[0,\infty]$ and $v\in\calv$.
Then
\begin{equation}\label{eq:residual_general}
\norm{\ns}{v-I_{X_n} v}
\leq
C_\beta \gamma^{-1} \delta_n \norm{\calv}{v},\;\;n\in\N,
\end{equation}
where
\begin{equation}\label{eq:delta_n}
\delta_n
\coloneqq
\begin{cases}
n^{\frac{1-\beta}{2}} \cdot \bar e_n,&\beta\in[0,1],\\
n^{\frac{1-\beta}{2\beta}} \cdot \bar e_n^{1/\beta},&\beta>1,
\end{cases}
\end{equation}
with $C_\beta\coloneqq c_{e}\cdot c_\beta^{-1}$.
\end{theorem}
\begin{proof}
We first consider a generic point set $X_{n-1}\subset\calx$. 
Since $v\in \calv$, by Lemma~\ref{lemma:v} and the orthogonality of the residual we 
get that
\begin{align}\label{eq:h_vs_inf}
\norm{\ns}{r_{n-1}}^2
&= \left|\inner{\ns}{v - I_{X_{n-1}} v, v - I_{X_{n-1}} v}\right|
= \left|\inner{\ns}{v, v - I_{X_{n-1}} v}\right|\nonumber\\
&\leq \norm{\calv}{v} \norm{\ell_\infty(\calx)}{r_{n-1}},
\end{align}
where we may assume $\norm{\calv}{v} \neq 0$, otherwise the statement is trivially verified.
Inserting this bound in~\eqref{eq:bound_ri_second} gives
\begin{equation*}
\rho_{n,\beta}
\geq
\begin{cases}
\frac{c_\beta}{\norm{\calv}{v}}\norm{\ns}{r_{n-1}}^2, &\beta\geq1\\
&\\
\frac{c_\beta}{\norm{\calv}{v}^{1/\beta}} \norm{\ns}{r_{n-1}}^{1+\frac1\beta},&\beta\in(0,1).
\end{cases}
\end{equation*}
We can thus satisfy~\eqref{eq:lambda_hyp} by taking
\begin{equation*}
\Lambda_{n,\beta}
\coloneqq
\begin{cases}
\frac{\norm{\calv}{v}}{c_\beta}, &\beta\geq1\\
\frac{\norm{\calv}{v}^{1/\beta}}{c_\beta} \norm{\ns}{r_{n-1}}^{1-\frac1\beta},&\beta\in(0,1),
\end{cases}
\end{equation*}
where for $\beta\in(0,1)$ we may assume $\norm{\ns}{r_{n-1}}\neq 0$, otherwise $\norm{\ns}{r_{n}}=0$ and the statement follows.
We insert these values in~\eqref{eq:conv_lambda}, taking $j=0$ thus $m=n$. We have the following:
\begin{itemize}
\item For $\beta\geq 1$ the terms $\Lambda_j$ are constant in $j$, so we obtain
\begin{equation*}
\norm{\ns}{r_n}
\leq
\gamma^{-1} c_e^{\frac1{\beta}} \Lambda_{1} n^{\frac{1-\beta}{2\beta}} \bar e_n^{\frac{1}{\beta}}
=\gamma^{-1}c_e^{\frac1{\beta}}  c_\beta^{-1} \norm{\calv}{v} n^{\frac{1-\beta}{2\beta}} \bar e_n^{\frac{1}{\beta}},
\end{equation*}
and $c_e^{\frac1{\beta}}\leq c_{e}$ since $c_e\geq 1$.
\item For $\beta\in(0,1)$ instead $\Lambda_i$ is nondecreasing since $1-1/\beta\leq0$, thus
\begin{equation*}
\norm{\ns}{r_{n}}
\leq
\gamma^{-1} c_e^{\frac1{\beta}}  \Lambda_{n} n^{\frac{1-\beta}{2\beta}} \bar e_n^{\frac{1}{\beta}}
\leq
\gamma^{-1} c_e^{\frac1{\beta}}  c_\beta^{-1} \norm{\calv}{v}^{\frac{1}{\beta}} \norm{\ns}{r_{n-1}}^{1-\frac1\beta} 
n^{\frac{1-\beta}{2\beta}} \bar e_n^{\frac{1}{\beta}}
\end{equation*}
i.e.,
\begin{equation*}
\norm{\ns}{r_{n}}\norm{\ns}{r_{n-1}}^{\frac1\beta-1} 
\leq
\gamma^{-1} c_e^{\frac1{\beta}}  c_\beta^{-1} \norm{\calv}{v}^{\frac{1}{\beta}} 
n^{\frac{1-\beta}{2\beta}} \bar e_n^{\frac{1}{\beta}},
\end{equation*}
where $\norm{\ns}{r_{n}}^{\frac1\beta-1} \leq \norm{\ns}{r_{n-1}}^{\frac1\beta-1}$ thus $\norm{\ns}{r_{n}}^{\frac1\beta}\leq 
\norm{\ns}{r_{n}}\norm{\ns}{r_{n-1}}^{\frac1\beta-1}$. 
Raising to the $\beta$-power gives 
\begin{equation*}
\norm{\ns}{r_{n}}
\leq
\gamma^{-\beta} c_e  c_\beta^{-\beta} \norm{\calv}{v} n^{\frac{1-\beta}{2}} \bar e_n,
\end{equation*}
where now $\gamma^{-\beta} c_\beta^{-\beta}\leq \gamma^{-1} c_\beta^{-1}$.
\end{itemize}
For $\beta=0$ instead,~\eqref{eq:h_vs_inf} gives directly
\begin{equation*}
\norm{\ns}{r_{n-1}}^2
\leq \norm{\calv}{v} \norm{\ell_\infty(\calx)}{r_{n-1}}
\leq \norm{\calv}{v} \norm{\ell_\infty(\calx)}{P_{X_{n-1}}}\norm{\ns}{r_{n-1}},
\end{equation*}
and using the fact that $\norm{\ell_\infty(\calx)}{P_{X_{i-1}}}$ is nonincreasing (see~\eqref{eq:def_pf}) and the definition of weak $P$-greedy we get 
by~\eqref{eq:power_prod_vs_entropy} that 
\begin{align}\label{eq:conv_bound_beta_zero}
\norm{\ns}{r_{n}}
&\leq \norm{\ns}{r_{n-1}}
\leq \norm{\calv}{v} \norm{\ell_\infty(\calx)}{P_{X_{n-1}}}
\leq \norm{\calv}{v} \left(\prod_{i=1}^n \norm{\ell_\infty(\calx)}{P_{X_{i-1}}}\right)^{\frac1n}\nonumber\\
&\leq \norm{\calv}{v} \gamma^{-1}\left(\prod_{i=1}^n P_{X_{i-1}}(x_i)\right)^{\frac1n}
\leq \norm{\calv}{v} \gamma^{-1}c_{e}\delta_n,
\end{align}
concluding the proof.
\end{proof}

The theorem compares $\norm{\ns}{r_n}$ with the entropy number via $\delta_n=n^{-\frac{\min(\beta, 1)}{2}}(n^\frac12\bar e_n)^{\frac1{\max(\beta, 1)}}$.
For $\beta\in[0,1]$ we get a direct comparison and a penalization factor $n^{(1-\beta)/2}$ accounting for the amount of target adaptivity $\beta$, ranging 
between $P$-greedy and $f$-greedy. This is completely analogous to the corresponding results for the $\ell_\infty$ convergence of these algorithms 
(see~\cite{Wenzel2022c,Santin2024a}).
For $\beta\geq 1$ instead the entropy term is penalized by a vanishing exponent $1/\beta$, and the overall rate degrades up to reaching $n^{-1/2}$, which is 
the rate of~\cite{Santin2021}.
However, using Proposition~\ref{prop:lambda_convergence} we will see in Section~\ref{sec:sobolev_special} that we can significantly improve this rate for 
Sobolev kernels.

Staying for now under these general assumptions, we can extend the result to intermediate spaces between $\calv$ and $\ns$ using real interpolation 
(Section~\ref{sec:real_int}). The proof of the 
following result uses the same argument as in Corollary 4.4 and Proposition 4.5 in~\cite{Li2023}.
We remark that the result cannot be obtained directly by interpolation since the operator 
$v\mapsto I_{X_n} v$ with $X_n=X_n(v)$ is nonlinear.
\begin{corollary}\label{cor:theta}
Under the assumptions of Theorem~\ref{th:convergence}, suppose instead that $v\in (\ns, \calv)_{\theta,\infty}$ for a given $\theta\in(0,1)$.
Then we have
\begin{equation*}
\norm{\ns}{v-I_{X_n}v}
\leq 2 C_\beta^\theta \gamma^{-\theta}\delta_n^\theta \norm{(\ns,\calv)_{\theta,\infty}}{v},
\end{equation*}
where $C_\beta$ and $\delta_n$ are as in Theorem~\ref{th:convergence}.
\end{corollary}
\begin{proof}
We first need to prove that for any $u\in \ns$ and any $v_0\in \calv$ it holds
\begin{equation}\label{eq:bound_with_h}
\norm{\ns}{u-I_{X_n}u}\leq 2\left(\norm{\ns}{u-v_0} +\gamma^{-1} C_\beta\cdot \delta_n\norm{\calv}{v_0}\right),
\end{equation}
where the points are selected for the target $u$. This fact is proven in Appendix~\ref{app:bound_with_h}, since the argument requires little deviation from the 
proofs of Corollary 4.4 in~\cite{Li2023} and of 
Theorem~\ref{th:convergence}.

Applying this inequality to $u\coloneqq v$ (the target function of the greedy algorithm), and taking the infimum over $v_0$, we get, using the 
$K$-functional~\eqref{eq:K_funct}, that
\begin{align*}
\norm{\ns}{v-I_{X_n}v}
&\leq 2 \inf_{v_0\in \calv}\left(\norm{\ns}{v-v_0} + \gamma^{-1}C_\beta\cdot \delta_n \norm{\calv}{v_0}\right)\\
&= 2K\left(\gamma^{-1}C_\beta \delta_n, v\right)\\
&\leq 2\left(\gamma^{-1}C_\beta \delta_n\right)^\theta\sup_{\varepsilon>0}\varepsilon^{-\theta} 
K\left(\varepsilon, v\right)
\\
&= 2\left(\gamma^{-1}C_\beta \delta_n\right)^\theta \norm{(\ns, \calv)_{\theta,\infty}}{v},
\end{align*}
concluding the proof.
\end{proof}

We remark that both Theorem~\ref{th:convergence} and Corollary~\ref{cor:theta} are non-asymptotic and they work under minimal assumptions on $\calx$ and $k$. 
Smoothness of $k$ and regularity of $\calx$ enter the picture in Section~\ref{sec:notable}, when obtaining estimates on the entropy numbers, and in 
Section~\ref{sec:sobolev_special}, when specializing to Sobolev spaces.

\subsection{Discussion}\label{sec:discussion}
We discuss a number of aspects of the results of the previous section and relate them to the literature.

First, our main argument follows Section 4 of~\cite{Li2023}, which treats the Orthogonal Greedy Algorithm (OGA) in a Hilbert space for targets in the 
variation space $\mathcal L_1(\mathbb D)$ of a dictionary $\mathbb D$, defined in~\cite{Li2023} through expansions $f=\sum_ic_ig_i$, $g_i\in\mathbb D$, with 
norm $\inf\sum_i|c_i|$. 
Their proofs use $f\in\mathcal L_1(\mathbb D)$ only through the inequality $|\inner{}{f,h}|\leq\norm{\mathcal L_1(\mathbb D)}{f}\sup_{g\in\mathbb 
D}|\inner{}{h,g}|$. 
In our case $\mathbb D=k(\calx)$ and the supremum equals $\norm{\ell_\infty(\calx)}{h}$, so this inequality holds with the $\calv$-norm in 
place of the $\mathcal L_1(\mathbb D)$-norm, and their results apply to all of $\calv$. 
In particular, Theorem 4.3 and Corollary 4.4 of~\cite{Li2023} prove Theorem~\ref{th:convergence} and Corollary~\ref{cor:theta} for $\beta=1$ ($f$-greedy, 
i.e. the OGA), in terms of $e_n(\conv(k(\calx)))$.  
In general, $\mathcal L_1(k(\mathcal 
X))\subseteq\calv$ since any $v\coloneqq  \sum_{i} c_i k(\cdot, x_i)\in \mathcal L_1(k(\calx))$ trivially satisfies $v=v_{\mu}$ with 
$\mu\coloneqq \sum_{i}c_i \delta_{x_i}$, $\norm{TV}{\mu} \leq \sum_i|c_i|$.

Moreover, Theorem~\ref{th:convergence} extends significantly the analysis of~\cite{Santin2021}, where rates of order $n^{-1/2}$ were proved for $f$- and 
$f/P$-greedy ($\beta=1, \infty$, see Theorem 5.1 and Corollary 5.1), under the assumption that $k$ is continuous on $\calx$ and $\calx$ is 
bounded. These results apply to targets $v\in\ns$ such that there is $C>0$ and $q\in[1,\infty]$ such that
\begin{equation*}
|\inner{\ns}{v, f}|\leq C \norm{L_q(\calx)}{f} \;\;\fa f\in\ns, 
\end{equation*}
see (1.1) in~\cite{Santin2021}. Since $\calx$ is bounded and $k$ continuous, this class is clearly contained in $\calv$.

Furthermore, Corollary~\ref{cor:theta} covers the entire range from the full convergence rates of Theorem~\ref{th:convergence} (for $\theta=1$) to simple 
boundedness: for $\theta=0$ (see Section~\ref{sec:real_int}) we simply get
\begin{equation*}
\norm{\ns}{v-I_{X_n}v}
\leq \norm{\ns}{v}.
\end{equation*}
No rate can be expected in this case, but convergence without
rates holds for every $v\in\ns$ by~\cite{Albrecht2024}, which proves
$\norm{\ns}{v-I_{X_n}v}\to0$ for all $\beta\in[0,\infty]$ whenever the set of point evaluations $\{\delta_x:x\in\calx\}$ is totally bounded in the dual $\ns'$. 
This is equivalent to the compactness of $\ns\hookrightarrow\ell_\infty(\calx)$, i.e., to $e_n\to0$. Corollary~\ref{cor:theta} can thus be seen as a 
quantitative interpolation between this qualitative statement and the rates
of Theorem~\ref{th:convergence}.

Furthermore, our results provide $\ns$-norm convergence of kernel interpolation, which is a phenomenon that is widely studied in superconvergence, where 
however target-independent points are considered (see~\cite{Schaback1999a,Schaback2018a,Karvonen2026x,Wenzel2025b,Sloan2025}).
For kernels admitting a Mercer decomposition (e.g. with respect to the Lebesgue measure, see~\cite{Steinwart2012}), superconvergence applies in particular to 
power spaces $(\ns)_\theta$~\cite{Wenzel2026,Karvonen2026x}. Namely, letting $T_k:L_2(\calx)\to L_2(\calx)$ with $T_k(g) \coloneqq \int_\calx k(x, y) g(y) dy$, 
and letting $(\lambda_j, \varphi_j)$ be the eigenpairs of $T_k$, one 
can define for $\theta\in[0,1]$ the spaces
\begin{equation*}
(\ns)_{1+\theta}\coloneqq 
\left\{f \coloneqq \sum_{j=1}^\infty f_j \varphi_j: \sum_{j=1}^\infty f_j^2/\lambda_j^{1+\theta} < \infty \right\},
\end{equation*}
with $(\ns)_1=\ns$ and $(\ns)_2=T_k(L_2(\calx))$. 
Full superconvergence applies to $T_k(L_2(\calx))$ (Theorem 5.1 in~\cite{Schaback1999a}), which consists of Riesz representers of measures 
whose densities lie in $L_2(\calx)$. This space is included in our $\calv$ since for any 
$f\in\ns$ and $v\coloneqq T_k(g)$, $g\in L_2(\calx)$, we have
\begin{equation*}
|\inner{\ns}{v, f}|
\leq \norm{L_2(\calx)}{g} \norm{L_2(\calx)}{f}
\leq |\calx|^{1/2}\norm{L_2(\calx)}{g} \norm{L_\infty(\calx)}{f},
\end{equation*}
where $|\calx|^{1/2}$ is the Lebesgue measure of $\calx$, see also  Example 2.4 in~\cite{Santin2021}.
Superconvergence of intermediate orders applies to the power spaces with $\theta\in(0,1)$ (Corollary 10 in~\cite{Karvonen2026x}), which are norm 
equivalent to the real interpolation spaces $(\ns, T_k(L_2(\calx)))_{\theta,2}$. Since $(\theta, 2)$-interpolation spaces are included in $(\theta, 
\infty)$-ones, then $(\ns)_{1+\theta}\subset (\ns,\calv)_{\theta,\infty}$ is covered by Corollary~\ref{cor:theta} with $\theta\in(0,1)$. 
Apart from the Mercer power spaces, for any $X_n\subset\calx$ and $v\in\calv$ we have by~\eqref{eq:pf_bound} and ~\eqref{eq:h_vs_inf} that   
\begin{equation*}
\norm{\ns}{v-I_{X_n}v}\leq \norm{\ell_\infty(\calx)}{P_{X_n}} \norm{\calv}{v},
\end{equation*}
thus there is clearly superconvergence in $\calv$. We get analogous results for greedy points, but with an additional rate accounting for adaptivity and 
depending on $\beta$.

\subsection{Examples and notable cases}\label{sec:notable}

Theorem~\ref{th:convergence} and Corollary~\ref{cor:theta} apply to very general kernels and sets, as they express the error in terms of an entropy number 
without further bounds.
However, stricter assumptions on $k$ and $\calx$ allow one to derive decay rates of $\bar e_n$. We are going to list a few notable cases in this section. 
We repeatedly make use of the fact that, if $\ns$ is endowed with two equivalent norms, then the entropy numbers of the corresponding unit balls are equal up 
to 
multiplicative 
constants.

For the relevant case of Sobolev spaces on bounded domains $\calx\subset\R^d$ we get the following bound. 
Observe that, as in~\cite{Wenzel2024a}, we don't need to 
assume regularity of the boundary of $\calx$ but only of an enclosing set. This inclusion is sufficient to provide optimal rates, but could degrade the 
constants since they depend on the diameter of the larger set. 
This result follows directly from Corollary~\ref{cor:theta} and it provides the rate $n^{-\tau/d}$ for $\beta=1$ only. 
Section~\ref{sec:sobolev_special} will extend this to all $\beta\geq 1$ under additional conditions.

\begin{corollary}\label{cor:sobolev}
Let $d\in\N$ and let $\emptyset \neq\calx\subseteq\calx'\subset\R^d$ where $\calx'$ is a bounded Lipschitz domain. Let 
$k:\calx'\times\calx'\to\R$ be a strictly positive definite kernel such that $\calh_k(\calx') \asymp W_2^\tau(\calx')$, $\tau>d/2$ (i.e., the two spaces 
coincide as sets and have equivalent norms).

Then for any $v\in(\ns,\calv)_{\theta,\infty}$, $\theta\in (0,1]$, with the convention $(\ns,\calv)_{1,\infty}\coloneqq \calv$,
$\beta\in[0,\infty]$, and admissible $\gamma$, we have 
\begin{equation*}
\norm{\ns}{v-I_{X_n}v}
\leq C \gamma^{-\theta} n^{\frac{\theta}{\max(1,\beta)}\left(-\frac{\tau}{d}+\frac{1-\beta}{2}\right)} \norm{(\ns,\calv)_{\theta,\infty}}{v},
\end{equation*}
with $C>0$ depending on $\tau, k, d, \beta,\theta,\calx'$.
\end{corollary}
\begin{proof}
In this case we may replace $\ell_\infty(\calx')$ with $L_\infty(\calx')$, where $\calx'\subset\R^d$ satisfies an interior cone condition (Lemma 1.5 
in~\cite{Krieg2023}). 
It is a classical result (see e.g. equation (A.48) in~\cite{Steinwart2008}) that in this case $e_n(B_{\calh_k(\calx')}, L_\infty(\calx'))\asymp 
n^{-\tau/d}$,
where the equivalence constants depend on $\tau,d,k$, and the radius of a ball enclosing $\calx'$.
It follows that~\eqref{eq:delta_n} gives
\begin{equation}\label{eq:delta_n_sobolev}
\delta_n
=
\begin{cases}
C_e n^{-\frac{\tau}{d}+\frac{1-\beta}{2}},&\beta\in[0,1],\\
C_e n^{\frac{1}{\beta}\left(-\frac{\tau}{d}+\frac{1-\beta}{2}\right)},&\beta>1,
\end{cases}
\end{equation}
and inserting this bound in Corollary~\ref{cor:theta} or in Theorem~\ref{th:convergence} gives the result, where $C\coloneqq 2 C_\beta^\theta C_e^\theta$.
\end{proof}
% We remark that the same result applies under direct smoothness assumptions on $k$ (Theorem 6.26 
% in~\cite{Steinwart2008}). 

We now focus on $\beta=1$ for simplicity. Corollary~\ref{cor:theta} applies to power spaces $(\ns)_{1+\theta}$, as discussed in Section~\ref{sec:discussion}. 
When $\ns\asymp W_2^\tau(\calx)$ and $\calx$ has a boundary, these spaces are known to involve non-trivial boundary conditions (see~\cite{Karvonen2026x}). 
However, on domains such as the sphere $\calx\coloneqq \sphere\subset\R^d$  they have a direct characterization depending only on smoothness.
\begin{corollary}
Let $k$ be a zonal kernel on $\calx\coloneqq\sphere$ such that $\calh_k(\sphere)\asymp W_2^\tau(\sphere)$ with $\tau>(d-1)/2$. If  $v\in 
W_2^{\tau+\sigma}(\sphere)$ with
$\sigma\in(0,\tau]$, then there is $C>0$ such that $f$-greedy with $\gamma\in(0,1]$ gives
\begin{equation*}
\norm{W_2^\tau(\sphere)}{v-I_{X_n}v}
\leq C \gamma^{-\sigma/\tau} n^{-\frac{\sigma}{d-1}} \log(n+1)^{\frac{\sigma}{\tau}}\norm{W_2^{\tau+\sigma}(\sphere)}{v},\;\;n\in\N.
\end{equation*}
\end{corollary}
\begin{proof}
In this setting the power space is norm equivalent to a smoother Sobolev space, i.e.,
\begin{equation*}
(\calh_k(\sphere))_{1+\theta} = W_2^{(1+\theta)\tau}(\sphere), \;\;\theta\in(0,1],
\end{equation*}
see~\cite{Wendland2020a} or Example 2 in~\cite{Karvonen2026x}. 
Choosing $\sigma=\theta\tau\in (0, \tau)$ we can apply Corollary~\ref{cor:theta}, while Theorem~\ref{th:convergence} can be directly applied for $\sigma=\tau$.
By~\cite{Kushpel2012} we finally have $e_n(B_{\calh_k(\calx')}, L_\infty(\calx'))\leq C n^{-\tau/(d-1)}\log(n+1)$.
\end{proof}
We remark that estimates for $e_n$ are proven in~\cite{Gonzalez2024,Gonzalez2026} for more general kernels on the sphere and other manifolds.

\begin{remark}
Entropy numbers are known also for the mixed regularity Sobolev space $W_{2,\mathrm{mix}}^r(\calx)$, $\calx\coloneqq[0,1]^d\subset\R^d$, $r>0$. 
For $r>1/2$ these spaces are RKHSs with kernels given by tensor products of univariate Sobolev kernels, and the entropy numbers of the corresponding unit 
ball in $L_\infty(\calx)$ are bounded by
$c n^{-r}\log(n+1)^{(r+1/2)(d-1)}$ see~\cite{Vybiral2006}, and~\cite{Bilyk2026,Malykhin2026} for very recent improvements.
Usually these rates are obtained with structured point sets such as sparse grids~\cite{Bungartz2004} or hyperbolic crosses~\cite{Dung2018}. 
Theorem~\ref{th:convergence} shows that $f$-greedy reaches the same order without structured points. 
For general product kernels, the work~\cite{Albrecht2025} additionally introduced a tensor product greedy algorithm, which 
produces tensor-product grids with favorable computational scaling with respect to $d$. Extending our results to this setting is left for future work.
\end{remark}
\begin{remark}
Applying our results to the Gaussian kernel is possible but gives suboptimal rates.
Indeed, for sufficiently smooth $\calx'$ we have $e_n(B_{\ns},\ell_\infty(\calx))\asymp \exp(-c n^{1/(d+1)} 
(\log(n))^{d/(d+1)})$ (see~\cite{Kuhn2011,Steinwart2021}), thus we can apply the second case of Lemma~\ref{lemma:power_vs_entropy} with arbitrary but fixed 
$\bar e_n\leq C n^{-\alpha}$. Similarly, using the first case of Lemma~\ref{lemma:power_vs_entropy} with Proposition~\ref{prop:smooth_dictionary} works with 
abitrary but finite $s>0$. 
This algebraic rate is however significantly slower than expected. For example, when $d = 1$ it is known that the rate is approximately $(n!)^{-1/2}$ 
for any set of distinct points (equation (1.8) in~\cite{Karvonen2025}).
\end{remark}

Our new estimates cover also minimalistic assumptions~\cite{Iske2025} on $k,\calx$, and more broadly H\"older kernels on general metric 
spaces under the decay condition~\eqref{eq:box_dim}. This is related to the intrinsic dimension of $\calx'$, and it holds 
in particular if 
$\calx'\subset\R^d$ is bounded, in which case the rate is achieved by balls centered at quasi-uniform points in $\calx'$. The proof of the corollary is based 
on a classical connection between the entropy of a set and of its absolutely convex hull~\cite{Steinwart2000}.
\begin{corollary}\label{cor:holder}
Let $\emptyset\neq \calx\subseteq \calx'$, $(\calx',\rho)$ be a metric space, and let $d,C_{\calx'}>0$ be such that 
\begin{equation}\label{eq:box_dim}
\varepsilon_n(\calx',\rho)
\leq C_{\calx'} n^{-1/d},\;\; n\in\N.
\end{equation}
Let $k:\calx'\times\calx'\to\R$ be a strictly positive definite kernel with 
$\kappa_{\calx'}<\infty$ and such that there are $L>0, \alpha\in(0,1]$, and $r>0$ with 
\begin{equation}\label{eq:holder_kernel}
\norm{\calh_k(\calx')}{k(\cdot, x) - k(\cdot, y)}
\leq L \rho^\alpha(x,y) \;\;\fa x,y\in\calx' \text{ s.t. } \rho(x,y)\leq r.
\end{equation}
Then for all $\beta\in[0,\infty]$, admissible $\gamma\in(0,1]$, $v\in\calv$ we have
\begin{equation*}
\norm{\ns}{v-I_{X_n}v}\leq
C \gamma^{-1} n^{-\frac{\min(\beta,1)}{2}-\frac{\alpha}{d\max(\beta,1)}} \norm{\mathcal V}{v}.
\end{equation*}
\end{corollary}
\begin{proof}
First observe that for $x,y\in\calx'$ with $\rho(x,y)>r$ we can write
\begin{equation*}
\norm{\calh_k(\calx')}{k(\cdot, x)-k(\cdot, y)} 
=\sqrt{k(x,x)+k(y,y)-2k(x,y)} 
\leq 2 \kappa_{\calx'} 
\leq 2 \kappa_{\calx'} r^{-\alpha}\rho(x,y)^\alpha,
\end{equation*}
thus~\eqref{eq:holder_kernel} holds globally in $\calx'$ with the same exponent and constant $L'\coloneqq\max\{L, 2\kappa_{\calx'} r^{-\alpha}\}$.
By this global H\"older condition, the function $x\mapsto k(\cdot, x)$ 
maps a ball of radius $R>0$ with center $x_i\in\calx'$ in a ball of radius $L' R^\alpha$ with center $k(\cdot, x_i)\in \calh_k(\calx')$. 
By~\eqref{eq:box_dim} we can cover $\calx'$ with $n$ balls of any radius $R> C_{\calx'} n^{-1/d}$, and thus $k(\calx')$ can be covered by $n$ balls of 
radius $L' R^\alpha$, i.e.,  
\begin{equation*}
\varepsilon_n(k(\calx'), \calh_k(\calx'))\leq L' C_{\calx'}^{\alpha} n^{-\alpha/d}.
\end{equation*}
We can then apply Corollary~5 in \cite{Steinwart2000} (with $p=2$, $\beta=1/2$, $\alpha=\alpha/d$, $\gamma=0$), obtaining that there is $C'>0$ such that
\begin{equation*}
e_n\left(\conv(k(\calx')),\norm{\calh_k(\calx')}{})\right)
\le C' n^{-\frac12-\frac\alpha d},\;\; n\in\N,
\end{equation*}
proving the result by Theorem~\ref{th:convergence}.
\end{proof}

Observe that the global version of~\eqref{eq:holder_kernel} and the reproducing property imply that 
\begin{equation*}
|f(x)-f(y)| \leq \norm{\calh_k(\calx')}{k(\cdot, x)-k(\cdot, y)}\norm{\calh_k(\calx')}{f}\leq L' \norm{\calh_k(\calx')}{f}\rho(x,y)^\alpha\;\;\fa x,y\in\calx',
\end{equation*}
i.e., all functions in $\calh_k(\calx')$ are $\alpha$-H\"older with constant $L'\norm{\calh_k(\calx')}{f}$.
For $\calx\subset\R^d$, $\rho(x,y)=\|x-y\|$, and $\calx'$ a ball containing $\calx$, this implies that $\calh_k(\calx')\hookrightarrow 
C^{0,\alpha}(\overline{\calx'})$, thus in this case the proof could be obtained also by applying Proposition~\ref{prop:smooth_dictionary}, 
Lemma~\ref{lemma:power_vs_entropy}, and Theorem~\ref{th:convergence}.

Moreover, observe that the H\"older condition~\eqref{eq:holder_kernel} is often formulated as in Definition 3 in~\cite{Iske2025} or (2) in~\cite{Jeong2025}, 
i.e., there are $\eta\in(0,1]$, $M>0$ such that
\begin{equation}\label{eq:iske_holder}
|k(x, z) - k(y, z)|\leq M \|x-y\|^{\eta}\fa x,y,z\in\calx, \|x-y\|\leq r.
\end{equation}
Condition~\eqref{eq:holder_kernel} implies~\eqref{eq:iske_holder} with $\eta=\alpha$, $M=\kappa_{\calx'}L$, while~\eqref{eq:iske_holder} 
implies~\eqref{eq:holder_kernel} with $\alpha=\eta/2$, $L=\sqrt{2M}$, as can be seen by direct computation. 
Under~\eqref{eq:iske_holder}, for $\calx\subset\R^d$, generic $v\in\ns$, and assuming that the interpolation points $X_n$ are well distributed in the sense 
that there is $C>0$ with
\begin{equation*}
h_{X_n,\calx}\coloneqq \sup_{x\in \calx}\min_{y\in X_n}\|x-y\|\leq C n^{-1/d},
\end{equation*}
Proposition 7 in~\cite{Iske2025} gives $\norm{L_\infty(\calx)}{v-I_{X_n}v}\leq C' n^{-\eta/(2d)}\norm{\ns}{v}$, i.e. $n^{-\alpha/d}$ with $\alpha=\eta/2$. 
Corollary~\ref{cor:holder} transfers this rate to the $\ns$-norm for $v\in\calv$, with the additional adaptivity-dependent factor $n^{-\beta/2}$.

\begin{remark}
It is well known that continuous Cholesky factorization with complete pivoting is equivalent to $P$-greedy~\cite{Jeong2025,Pazouki2011,Santin2021c}, 
and that the residual diagonal is $P_{X_n}^2(x)$. 
The estimate of the entropy numbers in Corollary~\ref{cor:holder}, combined with the argument of Proposition 4.4 in~\cite{Santin2024a}, give for $\gamma=1$ 
and $\beta=0$ the decay $\norm{\ell_\infty(\calx)}{P_{X_n}}^2\leq C^2 n^{-2\alpha/d}$.
This rate recovers, on metric spaces, the known rates $n^{-1/d}$ for Lipschitz kernels ($\alpha=1/2$, Theorem 3.2 in~\cite{Jeong2025}) and 
$n^{-2/d}$ for $C^{1,1}$ kernels ($\alpha=1$, Theorem 5.3 in~\cite{Jeong2025}).
\end{remark}

\subsection{Sobolev kernels and doubling measures}\label{sec:sobolev_special}
We consider in more detail the Sobolev setting of Corollary~\ref{cor:sobolev}.
In addition to the general hypotheses of Section~\ref{sec:background}, we let now 
$\calx'\subset\R^d$ be a bounded Lipschitz domain and $k$ be such that $\calh_k(\calx')\asymp 
W_2^\tau(\calx')$ for some $\tau>d/2$. 
Let $\mu \in \mathcal{M}(\calx)$ be a finite positive Borel measure with support $S \coloneqq \supp(\mu) \subseteq \calx$, and let $v_{\mu}$ be its 
kernel mean embedding. 
We need two additional assumptions on the support of the measure (Assumption~\ref{assumption:local}) and on its behavior under scaling 
(Assumption~\ref{assumption:doubling}), under which we obtain $\beta$-independent rates for all $\beta\geq 1$, coinciding with those 
we got for $\beta=1$.
\begin{assumption}[Local rate]\label{assumption:local}
There exist constants $C_P, c_h > 0$ and $h_0 \in(0,1]$ such that for every finite 
$X_n \subset \calx$, every $x \in S$, and every $h \in (0, h_0]$ it holds
    \begin{equation*}
        \sup_{z \in S \cap \overline{B}(x, c_h h)} \dist(z, X_n) \le h
        \implies P_X(x) \le C_P h^{\tau - d/2}.
    \end{equation*}
\end{assumption}
Note that this assumption is satisfied whenever $S$ satisfies an interior cone condition, including the case $S = \calx$, simply by applying the standard 
Sobolev error estimate~\cite{Narcowich2004} in $S$.

\begin{assumption}[Doubling]\label{assumption:doubling}
There exists a constant $C_2 \ge 1$ such that
    \begin{equation*}
        \mu(B(z, 2r)) \le C_2 \mu(B(z, r)) \qquad \text{for all } z \in S \text{ and } r > 0.
    \end{equation*}
\end{assumption}

We first prove three lemmas. The first is a simple result on the sum of bump functions, which was already proven in the proof of Theorem 1 
in~\cite{DeMarchi2010} for 
$\tau\in\N$ and translation-invariant kernels. We give a general proof.
\begin{lemma}\label{lemma:orthogonality}
Let $\tau \ge 0$, let $\phi \in C_c^\infty(B(0, 1))$, and let $h \in (0, 1]$. For any $N \in \N$ and any points $z_1, \dots, z_N \in \R^d$ satisfying $|z_i - 
z_j| \ge 2h$ for all $i \ne j$, define
\begin{equation*}
\Phi_h(y) \coloneqq \sum_{i=1}^N \phi\left(\frac{y - z_i}{h}\right), \qquad y \in \R^d.
\end{equation*}
Then there exists a constant $C > 0$, depending only on $d$ and $\tau$, such that
\begin{equation}\label{eq:bump_sum}
\norm{W_2^\tau(\R^d)}{\Phi_h} \le C \sqrt{N}\, h^{d/2 - \tau} \norm{W_2^{\lceil \tau \rceil}(\R^d)}{\phi}.
\end{equation}
\end{lemma}
\begin{proof}
See Appendix~\ref{app:orthogonality}.
\end{proof}
The second lemma is the central tool of our analysis, and it shows that a small $\ns$-norm approximation of $v_\mu$ forces the power function to be small in 
the support of $\mu$.
\begin{lemma}\label{lemma:lower_set}
Under Assumption~\ref{assumption:local} and Assumption~\ref{assumption:doubling}, there exists a constant $C_\mu > 0$ such that for every finite $X \subset 
\calx$ and every $u > 0$ we have
\begin{equation*}
\mu\left(P_X>u\right)\coloneqq    \mu\big(\{x \in \calx: P_X(x) > u\}\big) \le C_\mu \|r_X\|_{\calh_k(\calx)} u^{-\frac{\tau}{\tau - d/2}},
\end{equation*}
where $r_X \coloneqq v_{\mu} - I_X v_{\mu}$.
\end{lemma}

\begin{proof}
Observe that we can restrict the proof to $E_u \coloneqq \{x \in S : P_X(x) > u\}$, since $\mu(\calx\setminus S) = 0$ and thus $\mu(P_X> u) = \mu(E_u)$.

We let $u_0 \coloneqq C_P h_0^{\tau - d/2}$ and first consider the case $0<u\leq u_0$, so that $h \coloneqq (u / C_P)^{\frac{1}{\tau - d/2}} \in (0, h_0]$. 
Thus, for every $x\in E_u$ we have $P_X(x)> u = C_P h^{\tau-d/2}$ with $h\in (0,h_0]$, so by Assumption~\ref{assumption:local} there is $z_x 
\in S \cap \overline{B}(x, c_h h)$ such that $\dist(z_x, X) > h$, i.e.,
\begin{equation*}
z_x\in S^h \coloneqq \{z \in S : \dist(z, X) \geq h\},
\end{equation*}
and in particular $S^h$ is nonempty if $E_u\neq\emptyset$, and is bounded since $S^h \subseteq S$.
We may then select a finite maximal $2h$-separated subset $\{z_1, \dots, z_N\} \subset S^h$, $N\in\N$, meaning that $|z_i - z_j| \ge 2h$ for all $i \ne j$.
We bound $N$ by a volume argument. Letting $x_0\in \R^d$ and $R>0$ be such that $S\subset B(x_0, R)$, the balls $B(z_i, h)$ are pairwise disjoint by 
definition and are contained in $B(x_0, R+1)$ since $z_i\in S^h\subset S\subset B(x_0, R)$ and $h \leq h_0\leq 1$. Then, letting $\omega_d$ be the volume of 
the unit ball in $\R^d$, we have
\begin{equation}\label{eq:N_bound}
N \omega_d h^d \leq \omega_d (R+1)^d \implies 
N \leq (R+1)^d h^{-d}.
\end{equation}
Moreover, by maximality of the covering for every $z_x$ there is an index $i \in \{1, \dots, N\}$ with $|z_x - z_i| < 2h$, and therefore $|x - z_i| \le |x - 
z_x| + |z_x - z_i| < (c_h + 2) h$, since $z_x\in \overline B(x, c_h h)$. Hence
\begin{equation}\label{eq:Eu_cover}
E_u \subseteq \bigcup_{i=1}^N B\big(z_i, (c_h + 2) h\big).
\end{equation}
We use this covering to estimate the measure of $E_u$. 
First we use the doubling condition of Assumption~\ref{assumption:doubling} for each $z_i\in S^h\subset S$, to move from radius $r_1\coloneqq (c_h+2)h$ 
to radius $r_2\coloneqq h/2$: after $k_0 \coloneqq \lceil \log_2(r_1/r_2)\rceil=\lceil \log_2(2c_h + 4) \rceil$ applications, we get
\begin{equation*}
\mu(B(z_i, (c_h + 2)h)) \leq C_2^{k_0} \mu(B(z_i, h/2)),
\end{equation*}
implying that
\begin{equation*}
\mu(E_u)\leq C_2^{k_0} \sum_{i=1}^N \mu(B(z_i,h/2)).
\end{equation*}
To estimate the right-hand side, we fix a nonnegative bump function $\phi \in C_c^\infty(B(0,1))$ with $\phi \equiv 1$ on $B(0, 1/2)$, and define
\begin{equation*}
\Phi_h(y)\coloneqq \sum_{i=1}^N \phi\left(\frac{y - z_i}{h}\right).
\end{equation*}
Since $\Phi_h$ is nonnegative and $\Phi_h(y)\geq 1$ on each $B(z_i, h/2)$, we get
\begin{equation*}
\sum_{i=1}^N \mu\big(B(z_i, h/2)\big)\leq \int_{\calx} \Phi_{h} \, d\mu.
\end{equation*}
Moreover, $(\Phi_{h})_{|X}=0$ since $B(z_i, h) \cap X = \emptyset$ by definition of $S^h$, thus $\Phi_{h}$ is orthogonal to $I_X v_{\mu}$. It 
follows that 
\begin{equation*}
\int_{\calx} \Phi_{h} \, d\mu
=\inner{\ns}{v_{\mu}, \Phi_{h}}
=\inner{\ns}{r_X, \Phi_{h}}
\leq \norm{\ns}{r_X} \norm{\ns}{\Phi_{h}}.
\end{equation*}
Now we use that the restriction from $\calh_k(\calx')$ to $\ns$ does not increase the norm
(Theorem~10.47 in \cite{Wendland2005}), the norm equivalence $\calh_k(\calx')\asymp W_2^\tau(\calx')$, the restriction from $W_2^\tau(\R^d)$ to  
$W_2^\tau(\calx)$, and Lemma~\ref{lemma:orthogonality} 
to obtain
\begin{equation*}
\norm{\ns}{\Phi_{h}} \leq C' \sqrt{N} h^{d/2-\tau} \norm{W_2^{\lceil \tau\rceil}(\R^d)}{\phi}.
\end{equation*}
Using~\eqref{eq:N_bound} and combining all inequalities gives thus
\begin{align*}
\mu(E_u) 
&\leq C_2^{k_0} \norm{\ns}{r_X} C' (R+1)^{d/2} h^{-d/2} h^{d/2-\tau} \norm{W_2^{\lceil \tau\rceil}(\R^d)}{\phi}\\
&= \bar C h^{-\tau} \norm{\ns}{r_X},
\end{align*}
where $\bar C\coloneqq C_2^{k_0} C' (R+1)^{d/2} \norm{W_2^{\lceil \tau\rceil}(\R^d)}{\phi}$. 
Since $h = (u/C_P)^{\frac{1}{\tau - d/2}}$, this gives
\begin{equation}\label{eq:mu_eu}
\mu(E_u)
\leq \bar C C_P^{\frac{\tau}{\tau - d/2}} u^{-\frac{\tau}{\tau-d/2}} \norm{\ns}{r_X},
\end{equation}
proving the result for $0< u\leq u_0$.

Finally, if $u\geq \kappa_\calx$ the set $E_u$ is empty since $P_X(x)\leq \kappa_\calx$ (see~\eqref{eq:max_pf}) and the statement is trivial, while for $u_0 < 
u < \kappa_{\calx}$ we 
apply~\eqref{eq:mu_eu} again to get 
\begin{equation*}
    \mu(E_u)
    \le \mu(E_{u_0})
    \le \bar C C_P^{\frac{\tau}{\tau - d/2}} \|r_X\|_{\calh_k(\calx)} u_0^{-\frac{\tau}{\tau - d/2}}
    \le \bar C C_P^{\frac{\tau}{\tau - d/2}}\left(\frac{\kappa_{\calx}}{u_0}\right)^{\frac{\tau}{\tau - d/2}} \|r_X\|_{\calh_k(\calx)} 
u^{-\frac{\tau}{\tau - d/2}}.
\end{equation*}
Taking $C_\mu \coloneqq \bar C C_P^{\frac{\tau}{\tau - d/2}} \max\big\{1, (\kappa_{\calx} / u_0)^{\frac{\tau}{\tau - d/2}}\big\}$ completes the proof.
\end{proof}

\begin{remark} 
    The proof of Lemma~\ref{lemma:lower_set} is a refined version of the classical fooling function argument used to obtain lower bounds on $\wce(\mu, X_n, W_2^\tau(\calx))$, the worst-case error of integration in $W_2^\tau(\calx)$~\cite[Sections~1.3.5 and~1.3.12]{Novak1988}.
    We sketch this argument.
    Assume for simplicity that $\mu$ is the Lebesgue measure and $\calx$ is open and convex.
    Let $q_X = \frac{1}{2} \min_{x, y \in X, x \neq y} \lVert x - y \rVert$ be the separation radius of an $n$-element set $X \subset \calx$.
    A volume argument as the one used in the proof of Lemma~\ref{lemma:lower_set} shows that there are $c_1, c_2 > 0$ independent of $X$ such that $c_1 q_X^{-d} \leq N \leq c_2 q_X^{-d}$ pairwise disjoint balls of radius $q_X$ that do not intersect $X$ can be placed inside $\calx$.
    Let $\Phi(x) = \sum_{i=1}^N \phi((x-z_i)/q_X)$, where $\phi \in C_c^\infty(B(0,1))$ is non-negative and non-trivial and $z_i$ are the centers of the $N$ disjoint balls.
    Because $(\Phi)_{|X} = 0$ and $\Phi \in W_2^\tau(\mathcal{X})$, we have
    \begin{equation} \label{eq:fooling}
    \wce(\mu, X, W_2^\tau(\calx)) = \inf\limits_{w\in\R^n}\sup\limits_{\norm{W_2^\tau(\mathcal{X})}{f}\leq 1}\left|\int_\calx f \, d \mu - \sum_{i=1}^n w_i f(x_i)\right| \geq \frac{\int_\calx \Phi \, d \mu}{\norm{W_2^\tau(\mathcal{X})}{\Phi}} .
    \end{equation}
    Lemma~\ref{lemma:orthogonality} yields
    \begin{equation*}
        \norm{W_2^\tau(\mathcal{X})}{\Phi} \leq C \sqrt{N} q_X^{d/2-\tau} \leq C \sqrt{c_2} q_X^{-\tau} 
    \end{equation*}
    for some $C > 0$, while integration by substitution gives
    \begin{equation*}
        \int_\calx \Phi \, d \mu = \sum_{i=1}^N \int_\calx \phi\left(\frac{x - z_i}{q_X}\right) d x = \sum_{i=1}^N q_X^{d} \int_{\R^d} \phi(x) d x \geq c_1 \int_{\R^d} \phi(y) \, d y .
    \end{equation*}
    Plugging these estimates in~\eqref{eq:fooling} shows that the worst-case error is bounded from below by a multiple of $q_X^\tau$, which for quasi-uniform points behaves as $n^{-\tau/d}$. 
\end{remark}

Finally, we apply Lemma~\ref{lemma:lower_set} to prove that the $L_1(\calx, \mu)$-norm of (a power of) the power function needs to be similarly bounded.

\begin{lemma}\label{lemma:feedback}
Let $X_n\subset\calx$ be arbitrary and $\xi\in[0,1]$. Then, under the assumptions of Lemma~\ref{lemma:lower_set}, it holds that
\begin{equation*}
\int_\calx P^\xi_{X_{n-1}}d\mu \leq C_\Lambda   
\norm{\ns}{r_{n-1}}^{\xi\left(1 - \frac{d}{2\tau}\right)},\;\;r_{n-1}\coloneqq v_\mu-I_{X_{n-1}}v_\mu,
\end{equation*}
where $C_\Lambda\coloneqq \mu(\calx) + C_\mu\cdot \frac{2\tau-d}{d}$ and $C_\mu>0$ is the constant of Lemma~\ref{lemma:lower_set}.
\end{lemma}
\begin{proof}
We may assume $\norm{\ns}{r_{n-1}}\neq0$, otherwise Lemma~\ref{lemma:feedback} implies that $P_{X_{n-1}}=0$ $\mu$-almost everywhere.
For $\xi=0$ the bound is trivial since $\mu(\calx)\leq C_\Lambda$. Otherwise, for any $\varepsilon>0$ the layer cake formula and Lemma~\ref{lemma:lower_set} 
give
\begin{align*}
\int_\calx P_{X_{n-1}} d\mu
&=\int_0^\infty \mu\left(P_{X_{n-1}}>u\right) du
=\int_0^\varepsilon \mu\left(P_{X_{n-1}}>u\right) du + \int_\varepsilon^\infty \mu\left(P_{X_{n-1}}>u\right) du\\
&\leq \varepsilon \mu(\calx) + C_\mu  \norm{\ns}{r_{n-1}} \int_\varepsilon^\infty u^{-\tau/(\tau-d/2)} du\\
&\leq \varepsilon \mu(\calx) + \frac{C_\mu}{\tau/(\tau-d/2)-1}  \norm{\ns}{r_{n-1}} \varepsilon^{1-\tau/(\tau-d/2)}\\
&= \varepsilon \mu(\calx) +C_\mu\cdot \frac{2\tau-d}{d}  \norm{\ns}{r_{n-1}} \varepsilon^{1-\tau/(\tau-d/2)}.
\end{align*}
Taking now $\varepsilon\coloneqq \norm{\ns}{r_{n-1}}^{(\tau-d/2)/\tau}$ gives
\begin{align*}
\int_\calx P_{X_{n-1}} d\mu
&\leq \norm{\ns}{r_{n-1}}^{(\tau-d/2)/\tau}  \mu(\calx) + C_\mu\cdot \frac{2\tau-d}{d} 
\norm{\ns}{r_{n-1}}^{1+\frac{\tau-d/2}{\tau}(1-\frac{\tau}{\tau-d/2})}\\
&= \left(\mu(\calx) + C_\mu\cdot \frac{2\tau-d}{d}\right)  
\norm{\ns}{r_{n-1}}^{\frac{\tau-d/2}{\tau}},
\end{align*}
which is the desired bound for $\xi=1$. The general case follows by applying H\"older's inequality:
\begin{equation*}
\int_\calx P_{X_{n-1}}^\xi d\mu
\leq \mu(\calx)^{1-\xi} \left(\int_\calx P_{X_{n-1}} d\mu\right)^\xi
\leq \mu(\calx)^{1-\xi} C_\Lambda^\xi \norm{\ns}{r_{n-1}}^{\xi\cdot\frac{\tau-d/2}{\tau}},
\end{equation*}
and $\mu(\calx)^{1-\xi} C_\Lambda^\xi\leq C_\Lambda$ since $\mu(\calx)\leq C_\Lambda$.
\end{proof}

Combining these lemmas with Proposition~\ref{prop:lambda_convergence}, we obtain the full-rate convergence of $\beta$-greedy for functions in $\calv$, and 
for all $\beta\geq 1$. 
\begin{theorem}\label{th:sobolev_doubling}
Assume the hypotheses of Proposition~\ref{prop:lambda_convergence} and Lemma~\ref{lemma:lower_set} hold, and in particular $v=v_\mu$ with $\mu$ a positive 
finite Borel measure which satisfies Assumption~\ref{assumption:local} and Assumption~\ref{assumption:doubling}. Let $\bar e_n, c_e$ be as in 
Lemma~\ref{lemma:power_vs_entropy}, and assume $\bar e_n\leq C_e n^{-\tau/d}$ with $C_e\geq 1$ (e.g. via~\eqref{eq:delta_n_sobolev}).
Then for all $\beta\in[1, \infty]$ we have
\begin{equation}\label{eq:residual_sobolev}
\norm{\ns}{v - I_{X_n} v}
\leq c_v (n+1)^{-\frac{\tau}{d}},\;\;n\in\N_0,
\end{equation}
where 
\begin{equation}\label{eq:c_sobolev}
c_v \coloneqq \max\left\{1,\norm{\ns}{v}, (\gamma^{-1} c_e C_e  C_\Lambda \cdot 2^{\frac{3\tau}d-\frac12})^{2\tau/d}\right\}.
\end{equation}
\end{theorem}
\begin{proof}
We first prove that~\eqref{eq:lambda_hyp} is satisfied by taking
\begin{equation*}
\Lambda_n\coloneqq \int_\calx P^{1-\frac1\beta}_{X_{n-1}} d\mu.
\end{equation*}
Indeed, by~\eqref{eq:sup_rho_n} we have
\begin{equation*}
|r_{n-1}(x)| P_{n-1}(x)^{\frac1\beta-1}\leq \rho_{n,\beta} \implies
|r_{n-1}(x)| \leq \rho_{n,\beta} P_{n-1}^{1-\frac1\beta}(x),\;\;x\in\calx\setminus X_{n-1},
\end{equation*}
and then, proceeding as in the proof of Theorem~\ref{th:convergence} and using the definition of $v$, we get
\begin{equation}\label{eq:lambda_works}
\norm{\ns}{r_{n-1}}^2 = |\inner{\ns}{v, r_{n-1}}|
= \left|\int_\calx r_{n-1} \, d\mu\right|
\leq \rho_{n,\beta} \int_\calx P^{1-\frac1\beta}_{X_{n-1}} d\mu,
\end{equation}
which proves that~\eqref{eq:lambda_hyp} is satisfied. 
By Lemma~\ref{lemma:feedback} with $\xi\coloneqq 1-1/\beta\in[0,1]$ it holds that
\begin{equation}\label{eq:lambda_bound}
\Lambda_n
\leq 
C_\Lambda \norm{\ns}{r_{n-1}}^{\left(1-\frac1\beta\right)\left(1 - \frac{d}{2\tau}\right)},
\end{equation}
and $\Lambda_n$ is nonincreasing since $P_{X_n}$ is nonincreasing (see~\eqref{eq:pf_zero}).

We now apply Proposition~\ref{prop:lambda_convergence} with this $\Lambda_n$.
For $n\in\N$ we choose $j\coloneqq \lfloor n/2\rfloor$, thus $m=\lceil n/2\rceil$,
 $m^{(1-\beta)/(2\beta)} \leq 2^{(\beta-1)/(2\beta)} n^{(1-\beta)/(2\beta)}$, and $\bar e_m\leq C_e m^{-\tau/d}\leq C_e 2^{\tau/d} n^{-\tau/d}$ 
by assumption. Moreover, since $\Lambda_n$ is nonincreasing the bound~\eqref{eq:lambda_bound} gives
\begin{equation*}
\max\limits_{i=j+1,\dots, n}\Lambda_{i} 
= \Lambda_{\lfloor n/2\rfloor+1}
\leq C_\Lambda \norm{\ns}{r_{\lfloor n/2\rfloor}}^{\left(1-\frac1\beta\right)\left(1 - \frac{d}{2\tau}\right)}.
\end{equation*}
Then~\eqref{eq:conv_lambda} gives
\begin{align}\label{eq:tmp_sobolev_sharp}
\norm{\ns}{r_n}
&\leq
\gamma^{-1} c_e^{\frac1{\beta}} \left(\max\limits_{i=j+1,\dots, n}\Lambda_{i}\right) m^{\frac{1-\beta}{2\beta}} \bar e_m^{\frac{1}{\beta}}\nonumber\\
&\leq \gamma^{-1} c_e^{\frac1{\beta}} C_\Lambda \norm{\ns}{r_{\lfloor n/2\rfloor}}^{\left(1-\frac1\beta\right)\left(1 - 
\frac{d}{2\tau}\right)}2^{\frac{\beta-1}{2\beta}}n^{\frac{1-\beta}{2\beta}} 
C_e^{\frac{1}{\beta}} 2^{\frac{\tau}{\beta d}} n^{-\frac1\beta\cdot\frac{\tau}d}\nonumber\\
&\leq \gamma^{-1} 2^{\frac{\tau}{d}} c_e C_e C_\Lambda \norm{\ns}{r_{\lfloor n/2\rfloor}}^{\left(1-\frac1\beta\right)\left(1 - 
\frac{d}{2\tau}\right)}  n^{-\left(1-\frac1\beta\right)\left(-\frac\tau d + \frac12\right) -\frac\tau d},
\end{align}
where we used the fact that $(c_e C_e)^{1/\beta}\leq c_e C_e$, $2^{\frac{\beta-1}{2\beta}+\frac{\tau}{\beta d}} \leq 2^{\frac{\tau}d}$ since $\beta\geq1$, and 
computed
\begin{equation*}
\frac{1-\beta}{2\beta}-\frac{1}{\beta}\cdot\frac\tau d
= -\left(1-\frac1\beta\right)\left(-\frac\tau d + \frac12\right) -\frac\tau d.
\end{equation*}
We can conclude by induction that $\norm{\ns}{r_n}\leq c_v (n+1)^{-\tau/d}$, where $c_v$ is the constant in~\eqref{eq:c_sobolev}.
For $n=0$ we have $\norm{\ns}{r_0}=\norm{\ns}{v}\leq c_v$. Assume the statement holds for $i=0, \dots, n-1$. Then since $(\lfloor n/2\rfloor+1)\geq (n+1)/2$ we 
have
\begin{align*}
\norm{\ns}{r_{\lfloor n/2\rfloor}}^{\left(1-\frac1\beta\right)\left(1 - \frac{d}{2\tau}\right)}
&\leq \left(c_v(\lfloor n/2\rfloor+1)^{-\tau/d}\right)^{\left(1-\frac1\beta\right)\left(1 - \frac{d}{2\tau}\right)}\\
&\leq (c_v\cdot 2^{\tau/d})^{\left(1-\frac1\beta\right)\left(1 - \frac{d}{2\tau}\right)} 
\left(n+1\right)^{-\frac{\tau}{d}{\left(1-\frac1\beta\right)\left(1 - \frac{d}{2\tau}\right)}}
\\
&\leq c_v^{1-d/(2\tau)} \cdot 
2^{\frac{\tau}{d}-\frac12} \left(n+1\right)^{\left(1-\frac1\beta\right)\left(-\frac{\tau}{d}+\frac12\right)}.
\end{align*}
Inserting this into~\eqref{eq:tmp_sobolev_sharp}, and using $n\geq (n+1)/2$, gives
\begin{align*}
\norm{\ns}{r_n}
% &\leq \gamma^{-1} 2^{\frac{\tau}{\beta}} c_e C_e C_\Lambda c_v^{1-d/(2\tau)} \cdot 
% 2^{\frac{\tau}{d}-\frac12} \left(n+1\right)^{\left(1-\frac1\beta\right)\left(-\frac{\tau}{d}+\frac12\right)}  n^{-\left(1-\frac1\beta\right)\left(-\frac\tau d + 
% \frac12\right) -\frac\tau d}\\
&\leq \gamma^{-1} 2^{\frac{\tau}{d}} c_e C_e C_\Lambda c_v^{1-d/(2\tau)} \cdot 
2^{\frac{\tau}{d}-\frac12} \left(n+1\right)^{-\frac{\tau}{d}} 
2^{\left(1-\frac1\beta\right)\left(-\frac\tau d + \frac12\right) +\frac\tau d}\\
&\leq \bar C  \left(n+1\right)^{-\frac{\tau}{d}},
\end{align*}
with
\begin{equation*}
\bar C
\coloneqq \gamma^{-1} 2^{\frac{\tau}{d}} c_e C_e C_\Lambda c_v^{1-d/(2\tau)}2^{\frac{\tau}{d}-\frac12}2^{\left(1-\frac1\beta\right)\left(-\frac\tau d + 
\frac12\right) +\frac\tau d}
\leq \gamma^{-1} c_e C_e C_\Lambda c_v^{1-d/(2\tau)}2^{\frac{3\tau}{d}-\frac 12},
\end{equation*}
% since ${\frac{\tau}{d}+\frac{\tau}{d}-\frac12+\left(1-\frac1\beta\right)\left(-\frac\tau d + \frac12\right) 
% +\frac\tau d}\leq {\frac{3\tau}{d}-\frac 12}$.
thus $\bar C\leq c_v$ if
\begin{equation*}
\gamma^{-1} c_e C_e  C_\Lambda \cdot 2^{\frac{3\tau}d-\frac12}\leq c_v^{\frac{d}{2\tau}},
\end{equation*}
which follows from the definition of $c_v$, proving~\eqref{eq:residual_sobolev}.
\end{proof}
The corollary shows that, for doubling measures, the full scale $\beta\in[1,\infty]$ attains the rate $n^{-\tau/d}$ that Theorem~\ref{th:convergence} 
gives only for $\beta=1$. 
This applies in particular to sequential Bayesian quadrature ($\beta=\infty$, $\gamma=1$), for which this rate cannot be improved e.g. for the Lebesgue 
measure (see~\cite{Kanagawa2019,Novak2006}, and Section 2.3 in \cite{Krieg2023}). Moreover, the rate does not depend 
on the integrability of the density beyond the doubling condition. We further discuss this in Section~\ref{sec:numerics}.

We finally discuss two interesting side products of the proof of Theorem~\ref{th:sobolev_doubling}. 
First, for $\beta\geq 1$ equation~\eqref{eq:later_for_aposteriori} with~\eqref{eq:lambda_works}  give for any $j\in\{0, \dots, n-1\}$ that
\begin{equation}
\norm{\ns}{r_{n}}
\leq \gamma^{-1} (n-j)^{-\frac12}  \left(\int_\calx P_{j+1}^{1-\frac1\beta}d\mu\right) \left(\prod_{i=j+1}^{n} 
P_{X_{i-1}}(x_i)^{\frac1\beta}\right)^{\frac1{n-j}},
\end{equation}
which is an a-posteriori error bound whose terms are all computable along the iterations. In particular, for $f$-greedy ($\beta=1$) this does not even need the 
estimation of the integrals of the power function.

Moreover, we can bound the $L_1(\calx,\mu)$-norm of the power function, which 
measures how well the selected points are distributed according to $\mu$. 
For $\beta\geq 1$, the following proposition shows that this norm decays as 
$n^{-\tau/d+1/2}$. This decay is the mechanism underlying the additional rate of convergence in 
Theorem~\ref{th:sobolev_doubling}, showing that adaptively-selected points need to fill the support of $\mu$.
\begin{proposition}\label{prop:power_mu}
Under the assumptions of Theorem~\ref{th:sobolev_doubling}, for any $\beta\in[1,\infty]$ we have
\begin{equation} \label{eq:power_mu-eq}
\int_\calx P_{X_n}\,d\mu
\leq 
C_\Lambda c_v^{1-\frac{d}{2\tau}} (n+1)^{-\frac{\tau}{d}+\frac12},\;\; n\in\N.
\end{equation}
\end{proposition}
\begin{proof}
We simply plug~\eqref{eq:residual_sobolev} in Lemma~\ref{lemma:feedback} with 
$\xi=1$, which holds for arbitrary point sequences, obtaining
\begin{equation*}
\int_\calx P_{X_{n}} d\mu 
\leq C_\Lambda (c_v (n+1)^{-\frac{\tau}{d}})^{1-\frac{d}{2\tau}} 
= C_\Lambda c_v^{1-\frac{d}{2\tau}}  (n+1)^{-\frac{\tau}{d}+\frac12},
\end{equation*}
giving the result.
\end{proof}
Observe that the same proof applies to $\beta\in[0,1)$ using~\eqref{eq:residual_general} in place of~\eqref{eq:residual_sobolev}. This however results in the 
rate $n^{-\frac{\tau}{d}+\frac12 + \frac{1-\beta}{2}\left(1-\frac{d}{2\tau}\right)}$, which appears to be suboptimal. For example, for $\beta=0$ we have
\begin{equation*}
\int_\calx P_{X_{n}} d\mu
\leq \mu(\calx) \norm{\ell_\infty(\calx)}{P_{X_n}} 
\leq C \mu(\calx) n^{-\frac{\tau}d+\frac12},
\end{equation*}
using the bound of Theorem 8 in~\cite{Wenzel2021a}.
See Theorem~2.1 and its proof in~\cite{Karvonen2021} for estimates similar to~\eqref{eq:power_mu-eq} for quasi-uniform points.

\section{Numerical experiments}\label{sec:numerics}
We consider two quadrature examples on $\calx\coloneqq [0,1]^2$ with the purpose of simple illustration. Both are adapted from corresponding experiments 
in~\cite{Santin2021,Karvonen2026x}.
We use measures $\mu_1, \mu_{2,\alpha}$ with densities given by
\begin{equation*}
g_{1}(x)\coloneqq \chi_{S}(x), \;\; g_{2, \alpha}(x)\coloneqq \|x-x_0\|^{-\alpha},\; \alpha\in\{0.5, 1, 1.5, 1.8\},\;x_0\coloneqq (1/2,1/2),\;\;x\in\calx,
\end{equation*}
where $\chi_S$ is the indicator function of the support $S\coloneqq [0.3, 0.5]\times [0.6,0.8]$.
We use the Mat\'ern kernel $k(x, y)\coloneqq e^{-\|x-y\|}(1+\|x-y\|)$, whose native space is norm equivalent to $W_2^{\tau}(\calx)$, $\tau=5/2$. 
Both measures are such that $v_{\mu_1}, v_{\mu_{2,\alpha}}\in\calv$ by construction, and they satisfy the two assumptions of Section~\ref{sec:sobolev_special} 
on their 
support.
The setting thus fits into the assumptions of Theorem~\ref{th:sobolev_doubling} for 
$\beta\geq 1$, and of Theorem~\ref{th:convergence} for $\beta\in[0,1]$.

We run greedy algorithms with $\gamma=1$ and $\beta=0,1/2, 1, \infty$, selecting up to $n=500$ points from a $201\times 201$ uniform grid in $\calx$. 
For $\mu_{2,\alpha}$ we add $32$ equispaced points on each of the circles of radius
$2^{-j}$, $j=7,\dots,16$, centered at $x_0$, so that the selected points can
accumulate at the singularity. 
The computation of the reference integrals for evaluating the representers $v_{\mu_1}, v_{\mu_{2,\alpha}}$, their norms, and for computing the integral of the 
power 
functions, are evaluated numerically using a tensor product Gauss-Legendre quadrature rule on $S$ for 
$\mu_1$, and a radial product rule for $\mu_{2,\alpha}$. 

Since $g_1\in L_\infty(\calx)$, and $g_{2,\alpha}\in L_{p}(\calx)$ if and only if 
$p<2/\alpha$, it follows that uniform points are expected to give, for any $\delta>0$, worst-case errors
\begin{equation*}
\wce(\mu_{1}, X_n)\leq C n^{-\frac\tau d},\quad\quad
\wce(\mu_{2,\alpha}, X_n)\leq C n^{-\frac\tau d + \frac1d\left(\alpha+\delta-\frac d2\right)_+},
\end{equation*}
see e.g.~\cite{Kanagawa2019} and Section 6.7 in~\cite{Karvonen2026c}. 
On the other hand, convergence with rate $n^{-\tau/d}$ is expected for greedy algorithms for $\beta\geq 1$ (Theorem~\ref{th:sobolev_doubling}), and 
$n^{-\tau/d+(1-\beta)/2}$ for $\beta\in[0,1)$ (Theorem~\ref{th:convergence}). In both cases, the mean power function $\int_\calx P_{X_n} d\mu_i$ is expected to 
decay as $n^{-\tau/d+1/2}$ for $\beta\in \{0\}\cup[1, \infty]$ (Proposition~\ref{prop:power_mu} and~\cite{Wenzel2021a}).
For both measures we visualize the selected points, and report the corresponding normalized error $\wce(\mu_1, X_n)/\norm{\ns}{v_{\mu_1}}$ and power function 
$\mu_1(\calx)^{-1}\int_\calx P_{X_n} d\mu_1$, and the same for each $\mu_{2,\alpha}$.

\begin{figure}[h]
  \centering
  \includegraphics{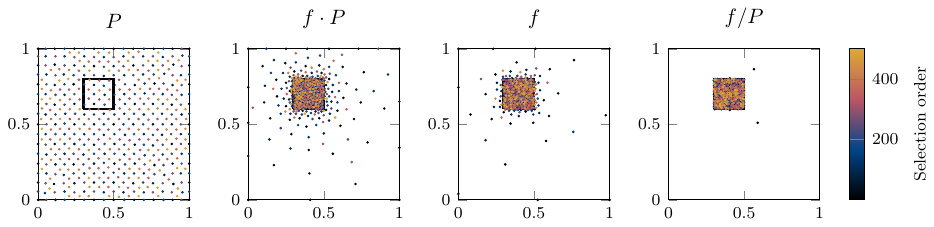}
  \caption{Measure $\mu_1$ (Lebesgue measure supported in the black square): Points selected by $P$-, $f\cdot P$-, $f$-, and $f/P$-greedy algorithms. }
  \label{fig:square-centers}
\end{figure}

\begin{figure}[h]
  \centering
  \includegraphics{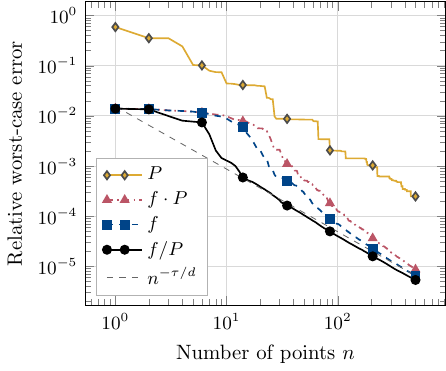}\hfill
  \includegraphics{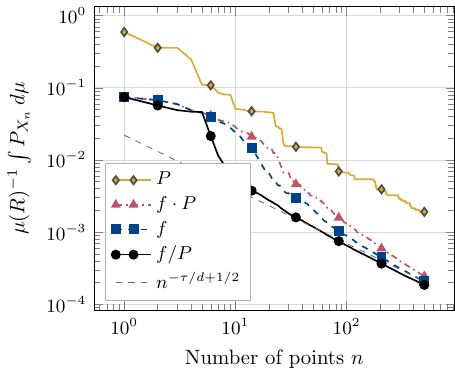}
  \caption{Measure $\mu_1$ (Lebesgue measure supported in the black square): Relative worst-case error (left), and $\mu_1$-integral of the power function 
(right).}
  \label{fig:square-convergence}
\end{figure}

The points selected for $\mu_1$ are in Figure~\ref{fig:square-centers}, where an increasing concentration inside the support $S$ is visible as $\beta$ 
increases. Observe that the theory predicts that the points need to fill the support of the measure, but are not necessarily confined here. 
The corresponding error rates (Figure~\ref{fig:square-convergence}) confirm the theory, with a smaller error for $\beta\to\infty$ caused by an 
increased point concentration. Observe that uniform points ($P$-greedy) provide the same rate but with a significantly larger constant, due to the fact 
the the points are spread in $\calx$. Moreover, the rates seem to apply also to $f\cdot P$-greedy ($\beta=1/2<1$).

\begin{figure}[t]
  \centering
  \includegraphics{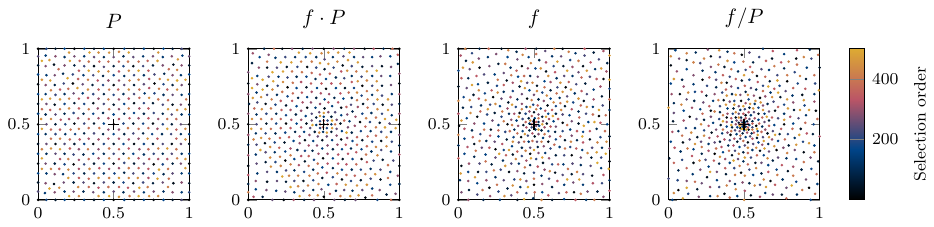}
  \caption{Measure $\mu_{2, 1.5}$ (measure with a singularity, marked as a cross): Points selected by $P$-, $f\cdot P$-, $f$-, and $f/P$-greedy 
algorithms.}\label{fig:singular-centers}
\end{figure}

\begin{figure}[t]
  \centering
  \includegraphics{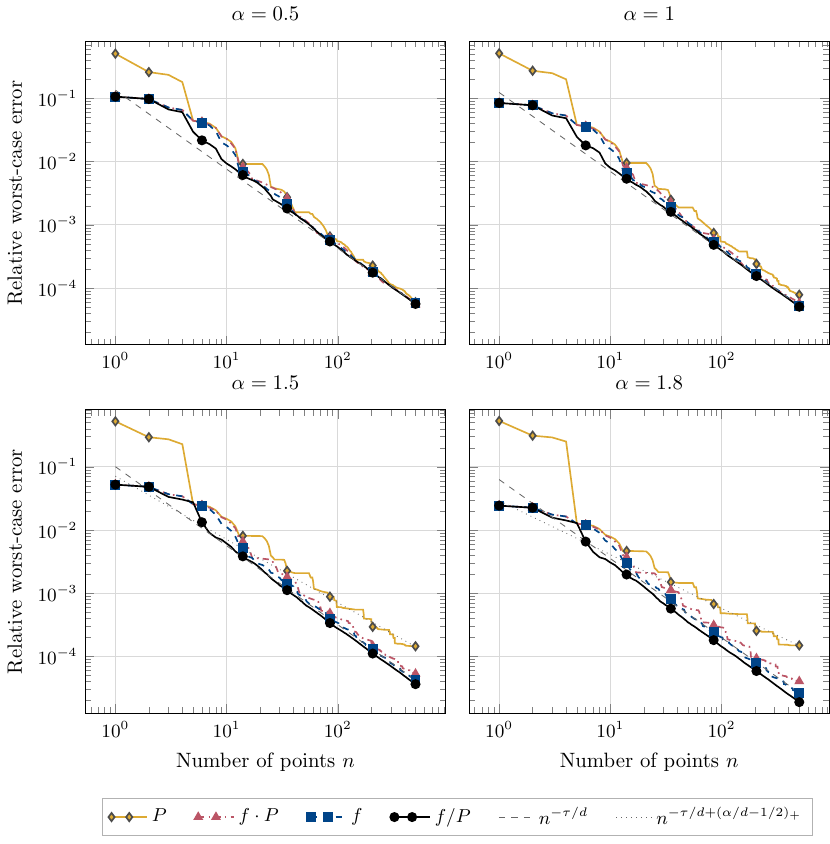}
  \caption{Measure $\mu_{2,\alpha}$ (measure with a singularity): Relative worst-case error for several
    values of $\alpha$.}\label{fig:singular-rates}
\end{figure}
For the measure $\mu_{2,\alpha}$ points are increasingly concentrated around the singularity as $\beta\to\infty$ (Figure~\ref{fig:singular-centers}, 
$\alpha=1.5$). The corresponding rates for $\alpha=0.5, 1, 1.5, 1.8$ are confirming the theoretical bound, with uniform points showing the expected 
$\alpha$-dependent rate, while $\beta$-greedy points keeping the rate $n^{-\tau/d}$ independently of $\alpha$. Interestingly, $f\cdot P$-greedy achieves the 
same rate.

\section{Conclusions and further work}\label{sec:conclusions}

We proved convergence rates in the native space norm for the whole scale of weak $\beta$-greedy kernel interpolation algorithms, including sequential Bayesian 
quadrature. 
The rates hold for kernel mean embeddings of bounded finitely additive signed measures, and they extend to real interpolation spaces between this class and the 
native space. 
They are governed by the entropy numbers of the unit ball of the native space in the uniform norm, or equivalently by those of the absolutely convex hull of 
the kernel translates. 
Since these quantities are monotone with respect to the domain and well studied, the results apply with no regularity assumptions on the 
boundary, and they cover Sobolev spaces on Euclidean domains and on spheres, spaces of mixed smoothness, and H\"older continuous kernels on metric spaces.

For Sobolev kernels and positive measures that are doubling on their support, we further showed that every $\beta$-greedy rule with $\beta\geq1$, and in 
particular sequential Bayesian quadrature, attains the rate $n^{-\tau/d}$, which cannot be improved in general. The key ingredient is the observation that a 
small native space error forces the power function to be small on the support of the measure, which also shows that the selected points are well 
distributed with respect to the $\mu$-average of the power function. The numerical experiments confirm these rates and illustrate that adaptive selection 
keeps the optimal rate for singular densities, for which uniform points converge more slowly.

Several questions remain open. The experiments suggest that the rate $n^{-\tau/d}$ also holds for $\beta\in(0,1)$, in particular for $f\cdot P$-greedy, while 
our bounds for this range are not sharp. It would also be interesting to extend the analysis of Section~\ref{sec:sobolev_special} to measures supported on
lower-dimensional sets, to signed measures and more general functionals, and to kernels with exponentially decaying entropy numbers, such as the Gaussian 
kernel. 
Finally, since the worst-case error equals the maximum mean discrepancy between $\mu$ and the quadrature rule~\cite{Smola2007}, our results also apply to the 
greedy compression of (empirical) measures. 
A comparison with coreset methods such as kernel thinning~\cite{Dwivedi2021}, and extensions to tensor-product greedy algorithms~\cite{Albrecht2025} and to 
randomized selection rules, are left to future work.

\section*{Acknowledgments}
G.S. is a member of INdAM-GNCS and of the UMI topic group ``Approximation Theory and applications''.
T.K. was supported by the Research Council of Finland grants 359183 (``Flagship
of Advanced Mathematics for Sensing, Imaging and Modelling'') and 368086 (``Inference
and approximation under misspecification'').
T.K. acknowledges the research environment provided by ELLIS Institute Finland.

The authors used Claude (Anthropic) for suggesting proof strategies, checking proofs, suggesting references, editing the text, and writing and testing the code 
for the numerical experiments. All results are verified by the authors, who take full responsibility for the content of the paper.

\bibliographystyle{abbrv}
 \bibliography{bibexport}

@Article{DeVore1996,
  Title                    = {Some remarks on greedy algorithms},
  Author                   = {DeVore, R. A. and Temlyakov, V. N.},
  Journal                  = {Adv. Comput. Math.},
  Year                     = {1996},
  Number                   = {2-3},
  Pages                    = {173--187},
  Volume                   = {5},
  Doi                      = {10.1007/BF02124742},
  Fjournal                 = {Advances in Computational Mathematics},
  ISSN                     = {1019-7168},
  Mrclass                  = {41A30 (65D15)},
  Mrnumber                 = {1399379},
  Mrreviewer               = {Gheorghe Coman},
  Url                      = {http://dx.doi.org/10.1007/BF02124742}
}

@book{Wendland2005,
  address =       {Cambridge},
  author =        {Wendland, H.},
  publisher =     {Cambridge University Press},
  series =        {Cambridge Monographs on Applied and Computational
                   Mathematics},
  title =         {Scattered {D}ata {A}pproximation},
  volume =        {17},
  year =          {2005},
  isbn =          {978-0521-84335-5; 0-521-84335-9},
}

@article{DeMarchi2005,
  author =        {De Marchi, Stefano and Schaback, Robert and
                   Wendland, Holger},
  journal =       {Adv. Comput. Math.},
  number =        {3},
  pages =         {317--330},
  title =         {Near-optimal data-independent point locations for
                   radial basis function interpolation},
  volume =        {23},
  year =          {2005},
  doi =           {10.1007/s10444-004-1829-1},
  issn =          {1019-7168},
  url =           {http://dx.doi.org/10.1007/s10444-004-1829-1},
}

@article{SchWen2000,
  author =        {Schaback, Robert and Wendland, Holger},
  journal =       {Numer. Algorithms},
  number =        {3},
  pages =         {239--254},
  title =         {Adaptive greedy techniques for approximate solution
                   of large {RBF} systems},
  volume =        {24},
  year =          {2000},
  doi =           {10.1023/A:1019105612985},
  issn =          {1017-1398},
  url =           {http://dx.doi.org/10.1023/A:1019105612985},
}

@article{Dutta2021a,
  author =        {Sourav Dutta and Matthew W. Farthing and
                   Emma Perracchione and Gaurav Savant and Mario Putti},
  journal =       {Journal of Computational Physics},
  pages =         {110378},
  title =         {A greedy non-intrusive reduced order model for
                   shallow water equations},
  volume =        {439},
  year =          {2021},
  doi =           {https://doi.org/10.1016/j.jcp.2021.110378},
  issn =          {0021-9991},
  url =           {https://www.sciencedirect.com/science/article/pii/
                  S0021999121002734},
}

@phdthesis{Mueller2009,
  author =        {M{\"u}ller, Stefan},
  school =        {Fakult{\"a}t f{\"u}r Mathematik und Informatik,
                   Georg-August-Universit{\"a}t G{\"o}ttingen},
  title =         {Komplexit{\"a}t und Stabilit{\"a}t von kernbasierten
                   Rekonstruktionsmethoden (Complexity and Stability of
                   Kernel-based Reconstructions)},
  year =          {2009},
  url =           {https://ediss.uni-goettingen.de/handle/11858/00-1735-0000-
                  0006-B3BA-E},
}

@article{Wenzel2022c,
  author =        {Wenzel, Tizian and Santin, Gabriele and
                   Haasdonk, Bernard},
  journal =       {Constructive Approximation},
  number =        {1},
  pages =         {45-74},
  title =         {Analysis of Target Data-Dependent Greedy Kernel
                   Algorithms: Convergence Rates for $f$-, {$f\cdot P$}-
                   and {$f/P$}-Greedy},
  volume =        {57},
  year =          {2023},
  doi =           {10.1007/s00365-022-09592-3},
  issn =          {1432-0940},
  url =           {https://doi.org/10.1007/s00365-022-09592-3},
}

@article{Santin2017x,
  author =        {G. Santin and B. Haasdonk},
  journal =       {Dolomites Research Notes on Approximation},
  pages =         {68--78},
  title =         {Convergence rate of the data-independent {$P$}-greedy
                   algorithm in kernel-based approximation},
  volume =        {10},
  year =          {2017},
  url =           {www.emis.de/journals/DRNA/9-2.html},
}

@article{Wenzel2021a,
  author =        {Tizian Wenzel and Gabriele Santin and
                   Bernard Haasdonk},
  journal =       {Journal of Approximation Theory},
  pages =         {105508},
  title =         {A novel class of stabilized greedy kernel
                   approximation algorithms: Convergence, stability and
                   uniform point distribution},
  volume =        {262},
  year =          {2021},
  doi =           {https://doi.org/10.1016/j.jat.2020.105508},
  issn =          {0021-9045},
  url =           {http://www.sciencedirect.com/science/article/pii/
                  S0021904520301441},
}

@article{Santin2024a,
  author =        {Santin, Gabriele and Wenzel, Tizian and
                   Haasdonk, Bernard},
  journal =       {SIAM Journal on Numerical Analysis},
  number =        {5},
  pages =         {2249-2275},
  title =         {On the Optimality of Target-Data-Dependent Kernel
                   Greedy Interpolation in Sobolev Reproducing Kernel
                   Hilbert Spaces},
  volume =        {62},
  year =          {2024},
  doi =           {10.1137/23M1587956},
  url =           {https://epubs.siam.org/doi/abs/10.1137/23M1587956},
}

@article{Li2023,
  author =        {Li, Yuwen and Siegel, Jonathan W.},
  journal =       {Mathematical Models and Methods in Applied Sciences},
  number =        {05},
  pages =         {779-802},
  title =         {Entropy-based convergence rates of greedy algorithms},
  volume =        {34},
  year =          {2024},
  doi =           {10.1142/S0218202524500143},
  url =           {https://doi.org/10.1142/S0218202524500143},
}

@article{Schaback2014c,
  author =        {Schaback, Robert},
  journal =       {Numerical Algorithms},
  month =         {Nov},
  number =        {3},
  pages =         {531--547},
  title =         {Greedy sparse linear approximations of functionals
                   from nodal data},
  volume =        {67},
  year =          {2014},
  doi =           {10.1007/s11075-013-9806-8},
  issn =          {1572-9265},
  url =           {https://doi.org/10.1007/s11075-013-9806-8},
}

@article{Santin2021,
  author =        {Santin, Gabriele and Karvonen, Toni and
                   Haasdonk, Bernard},
  journal =       {BIT Numerical Mathematics},
  month =         {Apr},
  title =         {Sampling based approximation of linear functionals in
                   reproducing kernel {H}ilbert spaces},
  year =          {2021},
  doi =           {10.1007/s10543-021-00870-3},
  issn =          {1572-9125},
  url =           {https://doi.org/10.1007/s10543-021-00870-3},
}

@article{Karvonen2026c,
  author =        {Mahsereci, Maren and Karvonen, Toni},
  journal =       {Foundations and Trends in Machine Learning},
  month =         {09},
  number =        {2-3},
  pages =         {121-240},
  title =         {Bayesian quadrature},
  volume =        {19},
  year =          {2026},
  doi =           {10.1108/FTMAL-06-2026-0132},
  issn =          {1935-8237},
  url =           {https://doi.org/10.1108/FTMAL-06-2026-0132},
}

@inproceedings{Kanagawa2019b,
  address =       {Red Hook, NY, USA},
  author =        {Kanagawa, Motonobu and Hennig, Philipp},
  booktitle =     {Proceedings of the 33rd International Conference on
                   Neural Information Processing Systems},
  publisher =     {Curran Associates Inc.},
  title =         {Convergence guarantees for adaptive {B}ayesian
                   quadrature methods},
  year =          {2019},
}

@inproceedings{Huszar2012,
  author =        {Huszar, Ferenc and Duvenaud, David},
  booktitle =     {Proceedings of the 28th Conference on Uncertainty in
                   Artificial Intelligence},
  editor =        {de Freitas, Nando and Murphy, Kevin},
  month =         {14--18 Aug},
  pages =         {375--384},
  publisher =     {PMLR},
  series =        {Proceedings of Machine Learning Research},
  title =         {Optimally-Weighted Herding is {B}ayesian Quadrature},
  volume =        {R10},
  year =          {2012},
  url =           {https://proceedings.mlr.press/r10/huszar12a.html},
}

@article{Albrecht2024,
  author =        {Albrecht, Kristof and Iske, Armin},
  journal =       {BIT Numerical Mathematics},
  month =         {Dec},
  number =        {1},
  pages =         {5},
  title =         {On the convergence of generalized kernel-based
                   interpolation by greedy data selection algorithms},
  volume =        {65},
  year =          {2024},
  doi =           {10.1007/s10543-024-01048-3},
  issn =          {1572-9125},
  url =           {https://doi.org/10.1007/s10543-024-01048-3},
}

@article{Karvonen2022,
  author =        {Karvonen, Toni},
  journal =       {Dolomites Res. Notes Approx.},
  pages =         {65--77},
  title =         {Error Bounds and the Asymptotic Setting in
                   Kernel-Based Approximation},
  volume =        {15},
  year =          {2022},
  doi =           {http://dx.doi.org/10.14658/pupj-drna-2022-3-7},
  url =           {https://drna.padovauniversitypress.it/2022/4/5},
}

@article{Schaback1999a,
  author =        {Schaback, R.},
  journal =       {Math. Comp.},
  number =        {225},
  pages =         {201--216},
  title =         {Improved error bounds for scattered data
                   interpolation by radial basis functions},
  volume =        {68},
  year =          {1999},
  doi =           {10.1090/S0025-5718-99-01009-1},
  issn =          {0025-5718},
  url =           {http://dx.doi.org/10.1090/S0025-5718-99-01009-1},
}

@article{Schaback2018a,
  author =        {Robert Schaback},
  journal =       {Journal of Approximation Theory},
  pages =         {1--19},
  title =         {Superconvergence of kernel-based interpolation},
  volume =        {235},
  year =          {2018},
  doi =           {https://doi.org/10.1016/j.jat.2018.05.002},
  issn =          {0021-9045},
  url =           {http://www.sciencedirect.com/science/article/pii/
                  S0021904518300650},
}

@article{Karvonen2026x,
  author =        {Karvonen, Toni and Santin, Gabriele and
                   Wenzel, Tizian},
  journal =       {IMA Journal of Numerical Analysis},
  month =         {12},
  pages =         {drag133},
  title =         {General superconvergence for kernel-based
                   approximation},
  year =          {2026},
  doi =           {10.1093/imanum/drag133},
  issn =          {0272-4979},
  url =           {https://doi.org/10.1093/imanum/drag133},
}

@article{Wenzel2025b,
  author =        {Wenzel, Tizian},
  journal =       {Mathematics of Computation},
  title =         {Sharp inverse statements for kernel interpolation},
  year =          {2025},
  doi =           {10.1090/mcom/4094},
}

@article{Sloan2025,
  author =        {Sloan, Ian H and Kaarnioja, Vesa},
  journal =       {BIT Numerical Mathematics},
  number =        {1},
  pages =         {10},
  publisher =     {Springer},
  title =         {Doubling the rate: improved error bounds for
                   orthogonal projection with application to
                   interpolation},
  volume =        {65},
  year =          {2025},
}

@article{Wirtz2013,
  author =        {Daniel Wirtz and Bernard Haasdonk},
  journal =       {Dolomites Res. Notes Approx.},
  pages =         {83--100},
  title =         {A Vectorial Kernel Orthogonal Greedy Algorithm},
  volume =        {6},
  year =          {2013},
  url =           {http://drna.padovauniversitypress.it/system/files/papers/
                  WirtzHaasdonk-2013-VKO.pdf},
}

@article{Kanagawa2019,
  author =        {Kanagawa, Motonobu and Sriperumbudur, Bharath K. and
                   Fukumizu, Kenji},
  journal =       {Foundations of Computational Mathematics},
  month =         {Feb},
  number =        {1},
  pages =         {155-194},
  title =         {Convergence Analysis of Deterministic Kernel-Based
                   Quadrature Rules in Misspecified Settings},
  volume =        {20},
  year =          {2020},
  doi =           {10.1007/s10208-018-09407-7},
  issn =          {1615-3383},
  url =           {https://doi.org/10.1007/s10208-018-09407-7},
}

@article{Carl1981,
  author =        {Carl, Bernd},
  journal =       {J. Funct. Anal.},
  number =        {3},
  pages =         {290--306},
  title =         {Entropy numbers, {$s$}-numbers, and eigenvalue
                   problems},
  volume =        {41},
  year =          {1981},
  doi =           {10.1016/0022-1236(81)90076-8},
  issn =          {0022-1236},
  url =           {http://dx.doi.org/10.1016/0022-1236(81)90076-8},
}

@book{Lunardi2018,
  author =        {Lunardi, Alessandra},
  publisher =     {Springer},
  title =         {Interpolation Theory},
  year =          {2018},
}

@book{Steinwart2008,
  author =        {Steinwart, Ingo and Christmann, Andreas},
  pages =         {xvi+601},
  publisher =     {Springer},
  series =        {Science + Business Media},
  title =         {Support Vector Machines},
  year =          {2008},
  doi =           {10.1007/978-0-387-77242-4},
  isbn =          {978-0-387-77241-7},
}

@article{Wenzel2024a,
  author =        {Wenzel, Tizian and Santin, Gabriele and
                   Haasdonk, Bernard},
  journal =       {IMA Journal of Numerical Analysis},
  month =         {03},
  number =        {2},
  pages =         {777-798},
  title =         {Stability of convergence rates: kernel interpolation
                   on non-{L}ipschitz domains},
  volume =        {45},
  year =          {2025},
  doi =           {10.1093/imanum/drae014},
  issn =          {0272-4979},
  url =           {https://doi.org/10.1093/imanum/drae014},
}

@article{Jeong2025,
  author =        {Sungwoo Jeong and Alex Townsend},
  journal =       {arXiv preprint arXiv:2509.13582},
  title =         {Convergence of Pivoted {C}holesky Algorithm for
                   {L}ipschitz Kernels},
  year =          {2025},
  url =           {https://arxiv.org/abs/2509.13582},
}

@phdthesis{Wenzel2023Thesis,
  author =        {Wenzel, Tizian},
  school =        {University of Stuttgart},
  title =         {Deep and greedy kernel methods: {A}lgorithms,
                   analysis and applications},
  year =          {2023},
}

@inproceedings{Smola2007,
  address =       {Berlin, Heidelberg},
  author =        {Smola, Alex and Gretton, Arthur and Song, Le and
                   Sch{\"o}lkopf, Bernhard},
  booktitle =     {Algorithmic Learning Theory},
  editor =        {Hutter, Marcus and Servedio, Rocco A. and
                   Takimoto, Eiji},
  pages =         {13--31},
  publisher =     {Springer Berlin Heidelberg},
  title =         {A {H}ilbert Space Embedding for Distributions},
  year =          {2007},
  isbn =          {978-3-540-75225-7},
}

@inproceedings{Briol2025,
  author =        {Briol, Francois-Xavier and Karvonen, Toni and
                   Gessner, Alexandra and Mahsereci, Maren},
  booktitle =     {Proceedings of the First International Conference on
                   Probabilistic Numerics},
  editor =        {Kanagawa, Motonobu and Cockayne, Jon and
                   Gessner, Alexandra and Hennig, Philipp},
  month =         {01--03 Sep},
  pages =         {84--94},
  publisher =     {PMLR},
  series =        {Proceedings of Machine Learning Research},
  title =         {A Dictionary of Closed-Form Kernel Mean Embeddings},
  volume =        {271},
  year =          {2025},
  url =           {https://proceedings.mlr.press/v271/briol25a.html},
}

@book{DeVore1993,
  author =        {DeVore, Ronald A and Lorentz, George G},
  publisher =     {Springer Science \& Business Media},
  title =         {Constructive approximation},
  volume =        {303},
  year =          {1993},
}

@book{Carl1990,
  author =        {Carl, Bernd and Stephani, Irmtraud},
  publisher =     {Cambridge University Press},
  series =        {Cambridge Tracts in Mathematics},
  title =         {Entropy, Compactness and the Approximation of
                   Operators},
  year =          {1990},
}

@article{Gao2004,
  author =        {Gao, Fuchang},
  journal =       {Bulletin of the London Mathematical Society},
  month =         {07},
  number =        {4},
  pages =         {460-468},
  title =         {Entropy of Absolute Convex Hulls in {H}ilbert Spaces},
  volume =        {36},
  year =          {2004},
  doi =           {10.1112/S0024609304003121},
  issn =          {0024-6093},
  url =           {https://doi.org/10.1112/S0024609304003121},
}

@article{Steinwart2000,
  author =        {Ingo Steinwart},
  journal =       {Journal of Approximation Theory},
  number =        {2},
  pages =         {302-328},
  title =         {Entropy of {$C(K)$}-Valued Operators},
  volume =        {103},
  year =          {2000},
  doi =           {https://doi.org/10.1006/jath.1999.3428},
  issn =          {0021-9045},
  url =           {https://www.sciencedirect.com/science/article/pii/
                  S0021904599934287},
}

@article{Siegel2022b,
  author =        {Siegel, Jonathan W. and Xu, Jinchao},
  journal =       {Foundations of Computational Mathematics},
  month =         {Apr},
  number =        {2},
  pages =         {481-537},
  title =         {Sharp Bounds on the Approximation Rates, Metric
                   Entropy, and $n$-Widths of Shallow Neural Networks},
  volume =        {24},
  year =          {2024},
  doi =           {10.1007/s10208-022-09595-3},
  issn =          {1615-3383},
  url =           {https://doi.org/10.1007/s10208-022-09595-3},
}

@article{Haasdonk2026b,
  author =        {Bernard Haasdonk and Gabriele Santin and
                   Tizian Wenzel and Daniel Winkle},
  journal =       {Applied Mathematics Letters},
  pages =         {110005},
  title =         {Refined rates of convergence for target-data
                   dependent greedy generalized interpolation with
                   Sobolev kernels},
  volume =        {181},
  year =          {2026},
  doi =           {https://doi.org/10.1016/j.aml.2026.110005},
  issn =          {0893-9659},
  url =           {https://www.sciencedirect.com/science/article/pii/
                  S0893965926001369},
}

@article{Steinwart2012,
  author =        {Steinwart, Ingo and Scovel, Clint},
  journal =       {Constructive Approximation},
  month =         {Jun},
  number =        {3},
  pages =         {363--417},
  title =         {Mercer's Theorem on General Domains: On the
                   Interaction between Measures, Kernels, and {RKHS}s},
  volume =        {35},
  year =          {2012},
  doi =           {10.1007/s00365-012-9153-3},
  issn =          {1432-0940},
  url =           {https://doi.org/10.1007/s00365-012-9153-3},
}

@article{Wenzel2026,
  author =        {Wenzel, Tizian},
  journal =       {arXiv preprint arXiv:2601.01808},
  title =         {Sharp inverse statements for kernel approximation:
                   Superconvergence and saturation},
  year =          {2026},
}

@article{Krieg2023,
  author =        {Krieg, David and Sonnleitner, Mathias},
  journal =       {IMA Journal of Numerical Analysis},
  month =         {03},
  number =        {3},
  pages =         {1346-1371},
  title =         {Random points are optimal for the approximation of
                   {S}obolev functions},
  volume =        {44},
  year =          {2023},
  doi =           {10.1093/imanum/drad014},
  issn =          {0272-4979},
  url =           {https://doi.org/10.1093/imanum/drad014},
}

@article{Wendland2020a,
  author =        {Wendland, Holger and K{\"u}nemund, Jens},
  journal =       {Advances in Computational Mathematics},
  month =         {Jul},
  number =        {4},
  pages =         {64},
  title =         {Solving partial differential equations on (evolving)
                   surfaces with radial basis functions},
  volume =        {46},
  year =          {2020},
  doi =           {10.1007/s10444-020-09803-0},
  issn =          {1572-9044},
  url =           {https://doi.org/10.1007/s10444-020-09803-0},
}

@article{Kushpel2012,
  author =        {Kushpel, A. and Tozoni, S. A.},
  journal =       {Constructive Approximation},
  month =         {Apr},
  number =        {2},
  pages =         {137-180},
  title =         {Entropy and Widths of Multiplier Operators on
                   Two-Point Homogeneous Spaces},
  volume =        {35},
  year =          {2012},
  doi =           {10.1007/s00365-011-9146-7},
  issn =          {1432-0940},
  url =           {https://doi.org/10.1007/s00365-011-9146-7},
}

@article{Gonzalez2024,
  author =        {Karina Gonzalez and Thaís Jordão},
  journal =       {Journal of Mathematical Analysis and Applications},
  number =        {2},
  pages =         {128121},
  title =         {A close look at the entropy numbers of the unit ball
                   of the Reproducing {H}ilbert Space of isotropic
                   positive definite kernels},
  volume =        {534},
  year =          {2024},
  doi =           {https://doi.org/10.1016/j.jmaa.2024.128121},
  issn =          {0022-247X},
  url =           {https://www.sciencedirect.com/science/article/pii/
                  S0022247X24000428},
}

@article{Gonzalez2026,
  author =        {Gonzalez, Karina and Jord{\~a}o, Tha{\'i}s},
  journal =       {Journal of Fourier Analysis and Applications},
  month =         {May},
  number =        {3},
  pages =         {55},
  title =         {Entropy Numbers of Reproducing Hilbert Space of Zonal
                   Positive Definite Kernels on Compact Two-Point
                   Homogeneous Spaces},
  volume =        {32},
  year =          {2026},
  doi =           {10.1007/s00041-026-10236-4},
  issn =          {1531-5851},
  url =           {https://doi.org/10.1007/s00041-026-10236-4},
}

@inproceedings{Iske2025,
  author =        {Iske, Armin},
  booktitle =     {2025 International Conference on Sampling Theory and
                   Applications (SampTA)},
  pages =         {1-4},
  title =         {On the Convergence of Irregular Sampling in
                   Reproducing Kernel {H}ilbert Spaces},
  year =          {2025},
  doi =           {10.1109/SampTA64769.2025.11133540},
}

@article{Vybiral2006,
  author =        {Vybiral, Jan},
  journal =       {Dissertationes mathematicae},
  pages =         {1--73},
  publisher =     {Instytut Matematyczny Polskiej Akademii Nauk},
  title =         {Function spaces with dominating mixed smoothness},
  volume =        {436},
  year =          {2006},
}

@article{Bilyk2026,
  author =        {Dmitriy Bilyk and Sebastian Neumayer and Tino Ullrich and
                   Bilyk, Dmitriy and Neumayer, Sebastian and
                   Ullrich, Tino},
  journal =       {arXiv preprint arXiv:2611.09495},
  title =         {The small ball problem for the {B}rownian sheet: sharp
                   bounds via entropy numbers in {$L_\infty$}},
  year =          {2026},
}

@article{Malykhin2026,
  author =        {Yu. Malykhin and V. Temlyakov},
  journal =       {arXiv preprint arXiv:2611.19907},
  title =         {A remark on the entropy numbers of mixed smoothness
                   classes},
  year =          {2026},
}

@article{Bungartz2004,
  author =        {Bungartz, Hans-Joachim and Griebel, Michael},
  booktitle =     {Acta Numerica 2004},
  editor =        {Iserles, AriehEditor},
  journal =       {Acta Numerica},
  pages =         {147–270},
  publisher =     {Cambridge University Press},
  title =         {Sparse grids},
  volume =        {13},
  year =          {2004},
}

@book{Dung2018,
  author =        {D{\~u}ng, Dinh and Temlyakov, Vladimir and
                   Ullrich, Tino},
  publisher =     {Springer},
  title =         {Hyperbolic cross approximation},
  year =          {2018},
}

@article{Albrecht2025,
  author =        {Albrecht, Kristof and Entzian, Juliane and
                   Iske, Armin},
  journal =       {Advances in Computational Mathematics},
  month =         {Mar},
  number =        {2},
  pages =         {14},
  title =         {Product kernels are efficient and flexible tools for
                   high-dimensional scattered data interpolation},
  volume =        {51},
  year =          {2025},
  doi =           {10.1007/s10444-025-10226-y},
  issn =          {1572-9044},
  url =           {https://doi.org/10.1007/s10444-025-10226-y},
}

@article{Kuhn2011,
  author =        {Thomas K{\"u}hn},
  journal =       {Journal of Complexity},
  number =        {5},
  pages =         {489-499},
  title =         {Covering numbers of {G}aussian reproducing kernel
                   {H}ilbert spaces},
  volume =        {27},
  year =          {2011},
  doi =           {https://doi.org/10.1016/j.jco.2011.01.005},
  issn =          {0885-064X},
  url =           {https://www.sciencedirect.com/science/article/pii/
                  S0885064X11000069},
}

@article{Steinwart2021,
  author =        {Ingo Steinwart and Simon Fischer},
  journal =       {Journal of Complexity},
  pages =         {101513},
  title =         {A closer look at covering number bounds for {G}aussian
                   kernels},
  volume =        {62},
  year =          {2021},
  doi =           {https://doi.org/10.1016/j.jco.2020.101513},
  issn =          {0885-064X},
  url =           {https://www.sciencedirect.com/science/article/pii/
                  S0885064X2030056X},
}

@article{Karvonen2025,
  author =        {Karvonen, Toni and Suzuki, Yuya},
  journal =       {IMA Journal of Numerical Analysis},
  month =         {07},
  number =        {4},
  pages =         {2344-2376},
  title =         {Approximation in {H}ilbert spaces of the Gaussian and
                   related analytic kernels},
  volume =        {46},
  year =          {2026},
  doi =           {10.1093/imanum/draf050},
  issn =          {0272-4979},
  url =           {https://doi.org/10.1093/imanum/draf050},
}

@article{Pazouki2011,
  author =        {Pazouki, Maryam and Schaback, Robert},
  journal =       {J. Comput. Appl. Math.},
  number =        {4},
  pages =         {575--588},
  title =         {Bases for kernel-based spaces},
  volume =        {236},
  year =          {2011},
  doi =           {10.1016/j.cam.2011.05.021},
  issn =          {0377-0427},
  url =           {http://www.ams.org/mathscinet-getitem?mr=2843040},
}

@incollection{Santin2021c,
  author =        {Gabriele Santin and Bernard Haasdonk},
  booktitle =     {Volume 1 System- and Data-Driven Methods and
                   Algorithms},
  editor =        {Peter Benner and Stefano Grivet-Talocia and
                   Alfio Quarteroni and Gianluigi Rozza and
                   Wil Schilders and Luís Miguel Silveira},
  pages =         {311--354},
  publisher =     {De Gruyter},
  title =         {Kernel methods for surrogate modeling},
  year =          {2021},
  doi =           {doi:10.1515/9783110498967-009},
  url =           {https://doi.org/10.1515/9783110498967-009},
}

@article{Narcowich2004,
  author =        {Francis J. Narcowich and Joseph D. Ward and
                   Holger Wendland},
  journal =       {Mathematics of Computation},
  number =        {250},
  pages =         {743-763},
  publisher =     {American Mathematical Society},
  title =         {Sobolev Bounds on Functions with Scattered Zeros,
                   with Applications to Radial Basis Function Surface
                   Fitting},
  volume =        {74},
  year =          {2005},
  issn =          {00255718, 10886842},
  url =           {http://www.jstor.org/stable/4100087},
}

@article{DeMarchi2010,
  author =        {De Marchi, Stefano and Schaback, Robert},
  journal =       {Adv. Comput. Math.},
  number =        {2},
  pages =         {155--161},
  title =         {Stability of kernel-based interpolation},
  volume =        {32},
  year =          {2010},
  doi =           {10.1007/s10444-008-9093-4},
  issn =          {1019-7168},
  url =           {http://www.ams.org/mathscinet-getitem?mr=2581232},
}

@book{Novak2006,
  author =        {Novak, Erich},
  publisher =     {Springer},
  title =         {Deterministic and stochastic error bounds in
                   numerical analysis},
  year =          {2006},
}

@article{Karvonen2021,
  author =        {Karvonen, Toni and Bachoc, Fran{\c{c}}ois},
  journal =       {arXiv preprint arXiv:2110.02810},
  title =         {Scale estimation and rate-unbiasedness for {G}aussian
                   processes under smoothness misspecification},
  year =          {2025},
}

@inproceedings{Dwivedi2021,
  author =        {Dwivedi, Raaz and Mackey, Lester},
  booktitle =     {Proceedings of Thirty Fourth Conference on Learning
                   Theory},
  editor =        {Belkin, Mikhail and Kpotufe, Samory},
  month =         {15--19 Aug},
  pages =         {1753--1753},
  publisher =     {PMLR},
  series =        {Proceedings of Machine Learning Research},
  title =         {Kernel Thinning},
  volume =        {134},
  year =          {2021},
  url =           {https://proceedings.mlr.press/v134/dwivedi21a.html},
}

@book{Novak1988,
    Author = "Novak, E.",
    Title = "Deterministic and Stochastic Error Bounds in Numerical Analysis",
    Publisher = "Springer-Verlag",
    Series = "Lecture Notes in Mathematics",
    Number = "1349",
    Year = "1988"
}
% \bibliography{biblio}

\appendix
\section{Additional proofs}\label{sec:proofs}

\subsection{Proof of Lemma~\ref{lemma:weak_beta_greedy}}\label{app:weak_beta_greedy}
% \begin{proof}[Proof of Lemma~\ref{lemma:weak_beta_greedy}]
\begin{proof}
We recall that we are assuming $\beta\in(0,\infty]$.
The definitions~\eqref{eq:beta_greedy} and~\eqref{eq:weak_beta_greedy} of the weak selection rule read
\begin{equation*}
\frac{\left|r_{n-1}(x_{n})\right|}{P_{X_{n-1}}(x_{n})}P_{X_{n-1}}(x_{n})^{\frac1\beta}
\geq
\gamma \rho_{n,\beta},
\end{equation*}
implying
\begin{equation*}
\frac{\left|r_{n-1}(x_{n})\right|}{P_{X_{n-1}}(x_{n})}
\geq
\gamma \cdot \rho_{n,\beta} \cdot P_{X_{n-1}}(x_{n})^{-\frac1\beta}.
\end{equation*}
Inserting this inequality in~\eqref{eq:norm_split} written for $x\coloneqq x_{n}$, we obtain that
\begin{equation*}
\norm{\ns}{r_{n}}^2
=\norm{\ns}{r_{n-1}}^2 - \frac{|r_{n-1}(x_{n})|^2}{P_{X_{n-1}}^2(x_{n})}
\leq
\norm{\ns}{r_{n-1}}^2 - \gamma^2\cdot\frac{\rho_{n,\beta}^2}{P_{X_{n-1}}(x_n)^{2/\beta}},
\end{equation*}
which proves~\eqref{eq:lemma_rho_case}.
We now lower bound $\rho_{n,\beta}$ depending on $\beta$:
\begin{itemize}
\item If $\beta\geq1$ we use the bound
\begin{equation}\label{eq:max_pf}
P_{X_{n-1}}(x)
\leq \norm{\ell_\infty(\calx)}{P_{X_{n-1}}}
\leq \norm{\ell_\infty(\calx)}{P_{\emptyset}}
= \kappa_\calx,
\end{equation}
and since $1/\beta-1<0$ we get
\begin{equation*}
P_{X_{n-1}}(x)^{\frac1\beta-1}
\geq \kappa_\calx^{\frac1\beta-1}
= c_\beta,
\end{equation*}
and thus
\begin{equation*}
|r_{n-1}(x)| P_{X_{n-1}}(x)^{\frac1\beta-1}
\geq |r_{n-1}(x)| c_\beta.
\end{equation*}
Taking the supremum over $x\in \calx\setminus X_{n-1}$ on both sides gives
\begin{equation}\label{eq:rho_lower_beta_geq_1}
\rho_{n,\beta}
\geq \norm{\ell_\infty(\calx)}{r_{n-1}} c_\beta,
\end{equation}
since $|r_{n-1}(x)|=0$ for $x\in X_{n-1}$.

\item If instead $\beta\in(0,1)$ we use the standard error bound~\eqref{eq:pf_bound} to get for $x\in \calx$ that
\begin{equation*}
|r_{n-1}(x)|\leq P_{X_{n-1}}(x)\norm{\ns}{r_{n-1}}
\implies
P_{X_{n-1}}(x)
\geq \frac{|r_{n-1}(x)|}{\norm{\ns}{r_{n-1}}},
\end{equation*}
implying, since $1/\beta-1>0$, that
\begin{equation*}
|r_{n-1}(x)|P_{X_{n-1}}(x)^{\frac1\beta-1}
\geq |r_{n-1}(x)| \left(\frac{|r_{n-1}(x)|}{\norm{\ns}{r_{n-1}}}\right)^{\frac1\beta-1}
= |r_{n-1}(x)|^{\frac1\beta} \norm{\ns}{r_{n-1}}^{1-\frac1\beta},
\end{equation*}
and, by taking again a supremum,
\begin{equation*}
\rho_{n,\beta} \geq \norm{\ell_\infty(\calx)}{r_{n-1}}^{\frac1\beta} \norm{\ns}{r_{n-1}}^{1-\frac1\beta}.
\end{equation*}
\end{itemize}
This proves both cases.
\end{proof}

\subsection{Proof of~\eqref{eq:bound_with_h}}\label{app:bound_with_h}
\begin{proof}
% \begin{proof}[Proof of~\eqref{eq:bound_with_h}]
We have $u\in\ns$ and $v_0\in \calv$. Define $r_{n} \coloneqq u-I_{X_n}u$, $D\coloneqq 
\norm{\ns}{u-v_0}$, and let $\delta_n$ be as in~\eqref{eq:delta_n}.
We are actually proving the stronger claim that
\begin{equation}\label{eq:corollary_stronger}
\norm{\ns}{u-I_{X_n}u}\leq 2\max\left(\norm{\ns}{u-v_0}, \gamma^{-1} C_\beta\cdot \delta_n\norm{\calv}{v_0}\right).
\end{equation}
Notice that we may assume $\norm{\ns}{r_{n-1}}\neq 0$, otherwise $\norm{\ns}{r_{n}}\leq \norm{\ns}{r_{n-1}}= 0$ and the statement is trivial. Moreover we may 
assume $\norm{\calv}{v_0}>0$, otherwise $v_0=0$ and~\eqref{eq:corollary_stronger} reduces to the obvious statement 
$\norm{\ns}{u-I_{X_n}u}\leq 2\norm{\ns}{u}$.

Proceeding as in the derivation of~\eqref{eq:h_vs_inf}, since $v_0\in\calv$ we obtain
\begin{align*}
\norm{\ns}{r_{n-1}}^2
&= \inner{\ns}{u, u - I_{X_{n-1}} u}
= \inner{\ns}{v_0, r_{n-1}}+\inner{\ns}{u-v_0, r_{n-1}}\\
&\leq \norm{\calv}{v_0} \norm{\ell_\infty(\calx)}{r_{n-1}} + \norm{\ns}{u-v_0}\norm{\ns}{r_{n-1}}\\
&= \norm{\calv}{v_0} \norm{\ell_\infty(\calx)}{r_{n-1}} +D\norm{\ns}{r_{n-1}},
\end{align*}
implying that
\begin{equation}\label{eq:tmp_diff_zero}
\norm{\ell_\infty(\calx)}{r_{n-1}}
\geq \frac{1}{\norm{\calv}{v_0}} \left(\norm{\ns}{r_{n-1}}^2-D\cdot\norm{\ns}{r_{n-1}}\right).
\end{equation}
Now we have two cases: either $\norm{\ns}{r_{n-1}}^2-D\cdot\norm{\ns}{r_{n-1}}\leq \norm{\ns}{r_{n-1}}^2/2$, which implies that 
$\norm{\ns}{r_{n}}\leq\norm{\ns}{r_{n-1}}\leq 2 D$, proving 
~\eqref{eq:corollary_stronger}, or $\norm{\ns}{r_{n-1}}^2-D\cdot\norm{\ns}{r_{n-1}}> 
\norm{\ns}{r_{n-1}}^2/2$, so that~\eqref{eq:tmp_diff_zero} gives
\begin{equation}\label{eq:tmp_diff}
\norm{\ell_\infty(\calx)}{r_{n-1}}
> \frac{\norm{\ns}{r_{n-1}}^2}{2\norm{\calv}{v_0}}.
\end{equation}
This inequality is valid for all indices $i=0,\dots, n-1$ since $\norm{\ns}{r_i}\geq\norm{\ns}{r_{n-1}}$, and then we can follow the proof of 
Theorem~\ref{th:convergence} by replacing~\eqref{eq:h_vs_inf} with~\eqref{eq:tmp_diff} (i.e., $\norm{\calv}{v_0}$ with $2\norm{\calv}{v_0}$) and 
obtain that
\begin{equation*}
\norm{\ns}{r_n}\leq 2 \gamma^{-1}C_\beta \norm{\calv}{v_0} \delta_n,
\end{equation*}
which again proves~\eqref{eq:corollary_stronger}.
\end{proof}

\subsection{Proof of Lemma~\ref{lemma:orthogonality}}\label{app:orthogonality}
\begin{proof}
Write $\Phi_h(y) = \Phi(y/h)$, where $\Phi(w) \coloneqq \sum_{i=1}^N \phi(w - w_i)$ and $w_i \coloneqq z_i / h$. By the Fourier characterization of 
$W_2^\tau(\R^d)$, there exist constants $c_1, c_2 > 0$, depending only on $d$ and $\tau$, such that
\begin{equation*}
c_1 \norm{W_2^\tau(\R^d)}{f}^2 \le \int_{\R^d} (1 + |\xi|^2)^\tau |\widehat{f}(\xi)|^2 \, d\xi \le c_2 \norm{W_2^\tau(\R^d)}{f}^2
\qquad \text{for all } f \in W_2^\tau(\R^d),
\end{equation*}
where $\widehat{f}(\xi) \coloneqq \int_{\R^d} f(y) e^{-i \xi \cdot y} \, dy$ denotes the Fourier transform of $f$.

Since $\widehat{\Phi_h}(\xi) = h^d \widehat{\Phi}(h\xi)$, the change of variables $\eta = h\xi$ gives
\begin{equation*}
\int_{\R^d} (1 + |\xi|^2)^\tau |\widehat{\Phi_h}(\xi)|^2 \, d\xi
= h^d \int_{\R^d} (1 + h^{-2}|\eta|^2)^\tau |\widehat{\Phi}(\eta)|^2 \, d\eta.
\end{equation*}
Because $h \in (0, 1]$, we have $1 + h^{-2}|\eta|^2 \le h^{-2}(1 + |\eta|^2)$. Moreover, since $1 + |\eta|^2 \ge 1$ and $\lceil \tau \rceil \ge \tau \ge 0$, we 
have $(1 + |\eta|^2)^\tau \le (1 + |\eta|^2)^{\lceil \tau \rceil}$. Applying Plancherel's theorem for the integer order $\lceil \tau \rceil$ yields a constant 
$c_3 > 0$, depending only on $d$ and $\tau$, such that
\begin{align*}
c_1 \norm{W_2^\tau(\R^d)}{\Phi_h}^2
&\le h^{d - 2\tau} \int_{\R^d} (1 + |\eta|^2)^{\lceil \tau \rceil} |\widehat{\Phi}(\eta)|^2 \, d\eta \\
&\le c_3 h^{d - 2\tau} \norm{W_2^{\lceil \tau \rceil}(\R^d)}{\Phi}^2.
\end{align*}
Finally, since $|w_i - w_j| = |z_i - z_j|/h \ge 2$ for all $i \ne j$ and $\supp(\phi) \subset B(0, 1)$, the functions $\phi(\cdot - w_i)$ are supported in the 
pairwise disjoint open balls $B(w_i, 1)$. Because $\lceil \tau \rceil \in \N_0$, the integer-order Sobolev norm splits orthogonally across disjoint supports, 
giving
\begin{equation*}
\norm{W_2^{\lceil \tau \rceil}(\R^d)}{\Phi}^2
= \sum_{i=1}^N \norm{W_2^{\lceil \tau \rceil}(\R^d)}{\phi(\cdot - w_i)}^2
= N \norm{W_2^{\lceil \tau \rceil}(\R^d)}{\phi}^2.
\end{equation*}
Combining the last two displays and taking square roots proves~\eqref{eq:bump_sum} with $C \coloneqq \sqrt{c_3 / c_1}$.
\end{proof}

% 
% \subsection{Proof of the equivalence between $\mathcal L_1(k(\calx))$ and $\calv$}
% \begin{proof}
% ...
% \end{proof}

\end{document}